\documentclass[11pt]{amsart}
\usepackage{etex}
\usepackage{diagbox}
\usepackage{array}
\usepackage{graphicx, pictex}
\usepackage{accents}
\usepackage{stmaryrd}
\usepackage{changepage}
\usepackage{float}
\restylefloat{table}
\usepackage{multirow}
\usepackage{accents}
\usepackage[dvipsnames]{xcolor}
\usepackage{amsmath,amssymb,amsthm,mathrsfs}
\allowdisplaybreaks
\usepackage{yfonts}
\usepackage{tikz}
\usepackage{fnpct}

\renewcommand{\d}{\partial}

\def\tildeu#1{\underaccent{\sim}{#1}}

\def\d{\Omega}

\def\Forall{\quad \hbox{ for all }}

\def\M{{\mathcal{M}}}

\newcommand{\tn}[1]{\lVert\kern-1pt\lvert{#1}\rvert\kern-1pt\rVert}
\def\<{{\langle}}
\def\>{{\rangle}}
\def\Forall{\quad \hbox{ for all }}

\def\d{\Omega}

\def\Forall{\quad \hbox{ for all }}

\def\d{\Omega}

\def\Forall{\quad \hbox{ for all }}

\def\tb#1{{\|\kern-1pt| #1 \|\kern-1pt|}}
\def\nm2#1#2{\|#1\|_{2,\d_{#2}}}

\def\R{\mathbb{R}}

 \theoremstyle{plain}
 \newtheorem{thm}{Theorem}[section]
 \numberwithin{equation}{section} 
 \numberwithin{figure}{section} 
 \theoremstyle{plain}
 \newtheorem{prop}[thm]{Proposition}
 \theoremstyle{plain}
 \theoremstyle{plain}
 \newtheorem{theorem}[thm]{Theorem}
 \theoremstyle{plain}
 \newtheorem{corollary}[thm]{Corollary}
\theoremstyle{plain}
 \newtheorem{remark}[thm]{Remark}
 \theoremstyle{plain}
 \newtheorem{lemma}[thm]{Lemma}

\def\M{{\mathcal{M}}}

\def\d{{\Omega}}

\def\Forall{\quad \hbox{ for all }}

\def\<{{\langle}}
\def\>{{\rangle}}
\def\R{\mathbb{R}}

\usepackage{amssymb}
\begin{document}

\title[High order approximation of upwinding Petrov-Galerkin]
{High order approximation in upwinding Petrov-Galerkin methods for a model convection-diffusion problem}

\author{Constantin Bacuta}
\address{University of Delaware,
Mathematical Sciences,
501 Ewing Hall, 19716, ORCID 0000-0001-9653-4725}
\email{bacuta@udel.edu}

\author{Mahdi Moosazadeh}
\address{University of Delaware,
Mathematical Sciences,
501 Ewing Hall, 19716}
\email{mahdimz@udel.edu}


\begin{abstract} For a family of bubble upwinding Petrov-Galerkin discretizations,  we prove  high order  approximation in the  discrete infinity norm.  Since the exponential bubble Petrov-Galerkin method fails to approximate well the exact solution for the mesh size that is not small enough,  we introduce a special polynomial  bubble upwinding  method, that is  related to  the exponential  bubble function method, and provides an order $n$ approximation of the  solution at the mesh nodes, for any $n\geq 2$. The proposed strategy   leads to new and more efficient discretizations for convection dominated problems, introducing  a new  approach to the analysis of  such methods.

\end{abstract}
\maketitle

\section{Introduction}

Consider   the singularly perturbed  convection-diffusion problem: \\ 
 Find $u$ defined on $\Omega$ such that 
\begin{equation}\label{PDE_RD}
   \left\{
\begin{array}{rcl}
     -\varepsilon\, \Delta u +\textbf{b}\cdot \nabla u =\ f & \mbox{in} \ \ \ \Omega,\\
      u =\ 0 & \mbox{on} \ \partial\Omega,\\ 
\end{array} 
\right. 
\end{equation}
for $\varepsilon>0$, $\textbf{b}=(b_1, b_2)^T \neq 0$,  and $b_1\geq 0, b_2\geq  0$ on $\Omega=(0, 1)\times (0,1) \subset\R^2$. 
We focus on the convection dominated case, where  $\varepsilon \ll 1$ and  $f \in L^2(\Omega)$.

The one dimensional version of \eqref{PDE_RD} with $\textbf{b}=1$  is: 
Find $u=u(x)$  on $[0, 1]$ such that
\begin{equation}\label{eq:1d-model}
\begin{cases}-\varepsilon\,  u''(x)+u'(x)=f(x),& 0<x<1\\ u(0)=0, \ u(1)=0. \end{cases}
\end{equation} 

The PDE models \eqref{PDE_RD},  \eqref{eq:1d-model}, and their   multi-dimensional  extensions   arise in  practice, for example when solving heat transfer problems in thin domains, as well as when using small step sizes in implicit time discretizations of parabolic problems, see for example  \cite{Lin-Stynes12} and  \cite{roos-stynes-tobiska-96}. In these cases,  the discretization  poses  numerical challenges due to the $\varepsilon$-dependence of the resulting linear systems. In addition, the solutions to these problems are characterized by  boundary layers, and are difficult to approximate using a standard finite element space, see for example \cite{Dahmen-Welper-Cohen12, EEHJ96,  linssT10, Roos-Schopf15, zienkiewicz2014}. 
There is a tremendous amount of literature addressing  these types of problems, for example  \cite{EEHJ96, linssT10, quarteroni-sacco-saleri07, Roos-Schopf15, zienkiewicz2014}. Our approaches to building the test spaces and on establishing  error analysis are based on seeking test spaces that lead to optimal discrete infinity error. 

In this paper, we investigate  an  upwinding Finite Element (FE) Petrov-Galerkin (PG) method, called %
\textit{Bubble Upwinding Petrov-Galerkin (BUPG)}  discretization based on  bubble modification of the test space. While the trial space is a standard continuous piecewise linear  FE space, the test space is obtained by modifying each basis function of the trial space using two bubble functions with special average values, and alternating signs to match  the convection direction. 
The idea of  bubble enriched test spaces  was introduced  for quadratic bubbles in \cite{zienkiewicz76}. A generalization of the method, using an arbitrary  generating bubble function was presented and analyzed in \cite{ UPG4CD, mybook, CRD-results, connections4CD, comparison4CD}. 
The goal of this paper is to extend the BUPG approximation theory presented in \cite{UPG4CD} and introduce new bubble upwinding discretizations that have higher order of approximation in the discrete infinity norm  and consequentially achieve a better closeness property.  

The paper is organized as follows.  In Section \ref{sec:FE}, we first  start with describing a general bubble upwinding Petrov-Galerkin discretization method. Next,  we present a special quadratic bubble method, the exponential  BUPG method, and important approximation results that are to be extended  for the higher order BUPG discretizations. 
 In Section \ref{sec:BnUPG}, we introduce the  BUPG with special higher degree polynomial  bubble functions and  present a general approximation  result where  we  prove  $\mathcal{O}(h^n)$-closeness property for any $n\geq 2$. 
In Section \ref{sec:BnConstruct}, we construct two families of special bubble functions of degree $n$ that fit the approximation framework of  Section \ref{sec:BnUPG}. 
 Numerical results are presented in Section \ref{sec:2DB2NR}. A summary of  our findings is given in Section \ref{sec:Conc}.
 
\section{Finite element  linear variational formulation}\label{sec:FE}
For an efficient introduction and comparison, we bring in general  BUPG settings and  results already presented in \cite{UPG4CD}. 

We use the following  notation for the finite element discretization of \eqref{eq:1d-model}:
\[ 
\begin{aligned}
a_0(u, v) & = \int_0^1 u'(x) v'(x) \, dx, \ (f, v) = \int_0^1  f(x) v(x) \, dx,\ \text{and}\\
b(v, u)& =\varepsilon\, a_0(u, v)+(u',v)  \ \text{for all} \ u,v \in V=Q=H^{1}_0(0,1).
\end{aligned}
 \]
A variational formulation of \eqref{eq:1d-model}  is:  Find $u \in Q:= H_0^1(0,1)$ such that
 \begin{equation}\label{VF1d}
b(v,u) = (f, v), \ \text{for all} \ v \in V=H^{1}_0(0,1).
\end{equation}
The existence and uniqueness of the solution of \eqref{VF1d} are well known, as presented for example in \cite{BJ-nc, BQ15, BQ17, bartels16, boffi-brezzi-fortin, braess, brenner-scott, demko23, ern-guermond, demko-oden}.

\subsection{The Petrov-Galerkin method  with bubble type test space } \label{sec:PG}
 Various  Petrov-Galerkin discretizations  for solving \eqref {VF1d} were considered in  \cite{UPG4CD, CRD-results, zienkiewicz76, mitchell-griffiths, roos-stynes-tobiska-96, zienkiewicz2014} and other related papers. 
 Following \cite{connections4CD, comparison4CD, UPG4CD}, we focus here on  a general class of upwinding PG discretizations based on a bubble modification of the  standard $C^0-P^1$ trial space $\M_h$.  

For defining the general BUPG discretization of  \eqref{eq:1d-model}, we  start by  dividing the interval $[0,1]$ into $N$  equal length subintervals using the nodes $0=x_0<x_1<\cdots < x_N=1$, with $h=1/N$ and $x_j =h\, j$,  $j=0,1, \cdots, N$. We define  the corresponding finite element discrete space  $\M_h$  as  the subspace of $Q=H^1_0(0,1)$, given by
 \[ 
 \M_h = \{ v_h \in Q \mid v_h \text{ is linear on each subinterval}\  [x_j, x_{j + 1}]\},
 \]
  i.e., $\M_h$ is the space of all {\it continuous piecewise linear  functions} with respect to the given nodes, that {\it are zero at $x=0$ and $x=1$}.  We consider the nodal basis $\{ \varphi_j\}_{j = 1}^{N-1}$ with the standard defining property $\varphi_i(x_j ) = \delta_{ij}$.  

For the trial space $\M_h \subset Q=H^1_0(0,1)$, a  general  Petrov-Galerkin method for solving \eqref{VF1d} chooses  a test space $V_h \subset V=H^{1}_0(0,1)$ that is, in general, different from $\M_h$. For introducing the  test space for the BUPG method, first we consider a continuous  bubble generating function $B:[0,h] \to\R$ with the  properties:
\begin{equation}\label{Bbounds}
B(0)=B(h)=0, \text{ and}
\end{equation}

\begin{equation}\label{b1}
\frac{1}{h}\, \int_0^h B(x)  \, dx=b \ \text{with} \ b>0.\\
\end{equation}
 Next, for $ i=1,2, \cdots, N$, we generate $N$ locally supported bubble functions  by translating $B$. We define $B_i:[0, 1] \to \R$ by $B_i(x)=B(x-x_{i-1})$ on $[x_{i-1}, x_i]$, and  extend it by zero to the entire interval $[0, 1]$. 
 To describe the BUPG test space  $V_h$, we  define  a generic test function  $g_j:=\varphi_j  + B_{j}-B_{j+1}$.  Then,  
 \[
 V_h:= \text{span} \{g_j\}_{j = 1}^{N-1} =\text{span} \{\varphi_j  + B_{j}-B_{j+1} \}_{j = 1}^{N-1}.
 \]

The BUPG discretization of 
\eqref{eq:1d-model} is: Find $u_h \in \M_h$ such that 
\begin{equation}\label{eq:1d-modelPG}
b(v_h, u_h) = \varepsilon\, a_0(u_h, v_h)+(u'_h,v_h) =(f,v_h) \ \Forall  v_h \in V_h. 
\end{equation}
The variational formulation \eqref{eq:1d-modelPG} admits a reformulation that uses only  {\it standard  linear finite element spaces}.  To describe the reformulation, consider a generic {\it test function} 
\[
v_h= \sum_{i=1}^{N-1} \gamma_i \varphi_i + \sum_{i=1}^{N-1}  \gamma_i (B_i - B_{i+1}) = \sum_{i=1}^{N-1} \gamma_i \varphi_i + \sum_{i=1}^{N}  (\gamma_i - \gamma_{i-1}) B_{i},
\]

where, we define $\gamma_0=\gamma_N=0$. By introducing the notation 
\[
B_h:=\sum_{i=1}^{N}  (\gamma_i - \gamma_{i-1}) B_{i},  \ \text{and } \  w_h:=  \sum_{i=1}^{N-1} \gamma_i \varphi_i ,
\]
we get that  
$v_h$ splits into a sum $v_h= w_h + B_h$ between a linear function in $\M_h$ and a bubble-type function that is a linear combination of all bubble functions used for constructing $V_h$.

 As presented in \cite{UPG4CD, mybook, connections4CD, comparison4CD}, 
for any $\displaystyle u_h=\sum_{j=1}^{N-1} u_j \varphi_j$ $\in \M_h$ and  \\ $v_h=w_h + B_h \in V_h$, we get
\begin{equation} \label{eq:bPGr}
 b(v_h, u_h) = \left (\varepsilon + bh\right )  (u'_h, w'_h) +  (u'_h, w_h).
\end{equation}

The problem \eqref{eq:1d-modelPG}  has the following  reformulation: \\  Find $u_h \in \M_h=C^0-P^1$ such that 
\begin{equation}\label{eq:UPGvf}
\begin{aligned}
 \left (\varepsilon +b\, h \right )  (u'_h, w'_h) +  (u'_h, w_h) & =F_{upg}(w_h), \ \text{where}\\  
F_{upg}(w_h) &:=(f, w_h )  + h\,  (f, w'_h  \sum_{i=1}^{N}   B_i),  w_h \in \M_h. 
\end{aligned}
\end{equation}
The reformulation \eqref{eq:UPGvf}, with $(\varepsilon +b\, h )$-coercivity  for the form $b(\cdot, \cdot)$ on $\M_h \times \M_h$ implies the existence and the uniqueness of the solution of \eqref{eq:1d-modelPG}.  

Using the  formula  \eqref{eq:bPGr}, the bubble UPG discretization for finding \\
$\displaystyle u_h= \sum_{i=1}^{N-1} u_i\, \varphi_i$, leads  to the  linear system 
\begin{equation}\label{1d-PG-ls}
\left ( \left (\frac{\varepsilon}{h} + b \right ) S+ C \right )\, U = F_{PG}, 
\end{equation}
where $S,C$  are $(N-1)\times (N-1)$ tridiagonal matrices:
\[
S=\text{tridiag}(-1, 2, -1),   \ C= \text{tridiag}\left (-\frac12, 0, \frac12 \right ), 
 \]
 and  the vectors \(U,F_{PG}\in\R^{N-1}\)  are defined by
 \[
 U:=\left [ u_1, u_2, \cdots, u_{N-1}\right ]^T,\quad F_{PG}:= \left [(f,g_1), (f,g_2), \cdots, (f,g_{N-1})\right]^T.
\]

We  note that  the matrix of the finite element  system  \eqref{1d-PG-ls} is 
\begin{equation} \label{eq:M4CDfe} 
M_{fe}= \text{tridiag}\left ( -\left (\frac{\varepsilon}{h} +b \right ) - \frac{1}{2},\  2\, \left (\frac{\varepsilon}{h} +b \right ),\  -\left (\frac{\varepsilon}{h} +b \right )+ \frac{1}{2} \right ),
\end{equation}
and the matrix $M_{fe}$ depends only on  $\frac{\varepsilon}{h} +b$. 

Next, following  \cite{UPG4CD, CRD-results}, we present   the  exponential bubble UPG  and the quadratic bubble UPG discretizations  for the model problem \eqref{VF1d}. 
\subsection{Upwinding PG with exponential bubble functions} \label{sec:Exponential-Bubbles} 
For  describing exponential  BUPG with the   discrete trial  space  
 $\M_h= \text{span}\{ \varphi_j\}_{j = 1}^{N-1}$, we define the discrete test space $V_h$ to be a  modification of   $\M_h$ by using  {\it exponential  bubble functions}. First, we define the bubble function $B=B^e$ on $[0, h]$ as the solution of the following boundary value problem
 \begin{equation}\label{eq:expB}
 -\varepsilon B'' -B' =1/h, \ B(0)=B(h)=0.
 \end{equation}
The unique solution of \eqref{eq:expB} is 
 \begin{equation}\label{eq:Be}
B^e(x)= B(x)=\frac{1 - e^{-\frac{x}{\varepsilon}}}{1 - e^{-\frac{h}{\varepsilon}}} - \frac{x}{h}, \ x \in [0, h].   
  \end{equation}

  By using the function $B^e=B$ and the general construction of Section \ref{sec:PG}, we define the set of bubble functions $\{B^e_1, B^e_2, \cdots,B^e_N\}$  on $[0, 1]$, where \\ $B^e_i(x)=B^e(x-x_{i-1})$ on $[x_{i-1}, x_i]$ and 
 \begin{equation}\label{eq:VhE}
 V_h:= \text{span} \{ \varphi_j + (B^e_{j}-B^e_{j+1}) \}_{j= 1}^{N-1}=\text{span} \{ g_j \}_{j= 1}^{N-1},
  \end{equation}
with $ g_j:=\varphi_j + (B^e_{j}-B^e_{j+1})$, $j=1,2,\cdots, N-1$.

 In this case, we have  
   \begin{equation}\label{IntexpB}
 b= \frac{1}{h}\,  \int_0^{h} B^e(x)\, dx = \frac{1}{2}\left (\coth(h/2\varepsilon) -  \frac{2\varepsilon}{h} \right )\   =  \frac{1}{2 t_e} - \frac{\varepsilon}{h}, \ \text{where} 
     \end{equation}
  \begin{equation}\label{eq:g0}
 t_e:=\tanh\left (\frac{h}{2\varepsilon}\right)= \frac{ e^{\frac{h}{2\varepsilon}} -e^{-\frac{h}{2\varepsilon}}} {e^{\frac{h}{2\varepsilon}} +e^{-\frac{h}{2\varepsilon}}}= \frac  {1- e^{-\frac{h}{\varepsilon}} }{1+e^{-\frac{h}{\varepsilon}} }.
  \end{equation}
By using  \eqref{eq:M4CDfe}, we obtain that  the matrix for the UPG finite element discretization with exponential bubble test space becomes
  \begin{equation} \label{eq:M4CDfeEB}
 M_{fe}^e = \text{tridiag}\left ( -\frac{1+t_e}{2t_e} ,\  \frac{1}{t_e},\   -\frac{1-t_e}{2t_e} \right ). \end{equation}

Below, we bring in results needed for a comprehensive presentation of what has been developed about BUPG convergence, and proved in  \cite{connections4CD}. These results are needed for extending 
the theory of BUPG to higher order polynomial test spaces in the next sections of this paper. 
\begin{theorem} \label{uFE}  Let $\displaystyle u_h := \sum_{i=1}^{N-1} u_i \varphi_i$  be the finite element solution of  \eqref{eq:1d-modelPG}  with the test space as defined in \eqref{eq:VhE}. Then $u_h$ coincides with the linear interpolant $I_h(u)$ of  the exact solution $u$ of the problem  \eqref{eq:1d-model} on the nodes $x_0,x_1, \ldots, x_N$.  Equivalently, we have that 
\[
u_j=u(x_j),\  j=1,2,\cdots,N-1.
\]
\end{theorem}

Theorem \ref{th:InvMfe}  gives a  useful formula for the inverse of the matrix $M_{fe}^e$  associated with the exponential BUPG discretization. In order to describe the formula and the main ideas of deducing it we used  the Green's function for the  problem  \eqref{eq:1d-model}, that is  
 \[ 
 G(x,s)=\frac{1}{e^\frac{1}{\varepsilon}-1} \begin{cases}(e^\frac{1}{\varepsilon}-e^\frac{x}{\varepsilon})(1-e^{-\frac{s}{\varepsilon}}),&0\leq s < x\\(e^\frac{x}{\varepsilon}-1)(e^\frac{1-s}{\varepsilon}-1),&x\leq s\leq 1.\end{cases}
 \]
We defined the $(N-1)\times (N-1)$ Green matrix $G^m$ with the entries 

  \begin{equation} \label{eq:Gm}
 G^m_{j, i} = G(x_j, x_i), \ \text{where} \ x_j=h\ \,j, j=1,2,\cdots, N-1.
\end{equation}
 
\begin{theorem}\label{th:InvMfe} The inverse  of the exponential bubble UPG finite element discretization matrix  \eqref{eq:M4CDfeEB} is given by

  \begin{equation} \label{eq:InvMfe}
(M^e_{fe})^{-1} = G^m. 
\end{equation}
\end{theorem}

 \begin{remark}\label{re:magicB} The result of Theorem \ref{th:InvMfe} holds for the matrix $M^e_{fe}$  of the exponential bubble UPG discretization. However, the formula  \eqref{eq:M4CDfe}  for the general UPG discretization matrix depends only on $\varepsilon$, $h$, and the average $b$ of the generating bubble $B$. Thus, if an arbitrary bubble $B$ has  the same average as
the average of the  exponential generating bubble $B^e$, then we have $(M_{fe})^{-1} = (M^e_{fe})^{-1} =G^m$.
 \end{remark}
%
\subsection{Quadratic bubble UPG  approximation} \label{ssec:B2} 

As motivated in \cite{UPG4CD},  for $h \geq 36.05\,  \varepsilon$, the function  $B^e(x)$ is identical to  $1- \frac{x}{h}$ from the computational point of view. Consequently, the error in computing  the dual vector   for the exponential BUPG could lead to significant  errors in estimating the  discrete solutions. 
The quadratic bubble UPG  for the model problem \eqref{VF1d}, was  discussed in  \cite{UPG4CD, CRD-results, zienkiewicz76, mitchell-griffiths, ZGHupwind76, zienkiewicz2014}. 
The main idea of the special  quadratic BUPG  approximation resides in choosing a special scaling parameter for  the generating bubble function, that leads to a second  order of approximation in the discrete infinity norm. The special  quadratic BUPG method is defined 
as follows. The discrete trial space is  the same as in the exponential BUPG, i.e., 
 $\M_h= \text{span}\{ \varphi_j\}_{j = 1}^{N-1}$.  The test space $V_h$ is a modification of $\M_h$, using \  {\it quadratic bubble functions}.  First, for a parameter $\beta>0$,  we define the bubble function $B$ on $[0, h]$ by
 \begin{equation} \label{eq:Bq}
B^q(x)= B(x)= \frac{3\, \beta}{h^2} x(h-x).
 \end{equation}
 Elementary calculations show that 
 \[
 b=\frac{1}{h}\int_0^h B^q(x)\, dx=\frac{\beta}{2}. 
 \] 
 By using the function $B$ and the general construction of Section \ref{sec:PG}, we define the set of bubble functions $\{B^q_1, B^q_2, \cdots,B^q_N\}$,  where we define  $B^q_i(x):=B^q(x-x_{i-1})$ on $[x_{i-1}, x_i]$ and  zero on the rest of $[0, 1]$. Then, the quadratic BUPG test space is 
 \[
 V_h:= \text{span} \{ \varphi_j + (B^q_{j}-B^q_{j+1}) \}_{j= 1}^{N-1}.
 \]
  Next, we  choose the parameter $\beta$  such that the quadratic bubble  $B^q$ and the exponential bubble $B^e$ have the same average $b$.  Imposing that $b=\frac{\beta}{2} =
   \frac{1}{2}\left (\coth(h/2\varepsilon) -  \frac{2\varepsilon}{h} \right )$ leads to the special choice for $\beta$ as 
\begin{equation}\label{eq:magicB}
\beta=\beta_q = \coth(h/2\varepsilon)  -
 \frac{2\,\varepsilon}{h}.  
\end{equation}
In this case, by using \eqref{eq:M4CDfe},  we  have $M^q_{fe} = M^e_{fe}$, and consequently, 
\begin{equation}\label{MqInv}
 (M^q_{fe})^{-1} = (M^e_{fe})^{-1} =G^m.
\end{equation}
The following result provides an error estimate for the special quadratic BUBG approximation.

\begin{theorem} \label{th:T}  Let  $f\in C^1([0, 1])$, and let  $u$  be the solution of  the  problem  \eqref{eq:1d-model}.   Let  $\displaystyle u_h=\sum_{i=1}^{N-1} u_i \varphi_i$ be  the solution of  quadratic BUPG discretization  \eqref{eq:1d-modelPG} with  scaling parameter $\beta=\beta_q$ given by \eqref{eq:magicB}. Assume  that, for a given $\varepsilon \ll 1$, the mesh size $h$ is chosen such that $e^{-\frac{h}{\varepsilon}} \leq h$. Then, 
 \begin{equation}\label{eq:ConvB2}
 \max_{j=\overline{1,N-1}}\  \left | u(x_j)-u_j \right | \leq  6\, \varepsilon \, \|f\|_\infty + \frac{3}{4}\, h^2\, \|f'\|_\infty . 
 \end{equation}
 \end{theorem}
We note that  for  $\varepsilon  \leq  h^2$, the hypothesis  $e^{-\frac{h}{\varepsilon}} \leq h$ is satisfied.  
 Thus, as a direct consequence of the Theorem \ref{th:T}, we obtain that the solution $u_h$ of the {\it  scaled quadratic} UPG method satisfies the inequality, 
  \begin{equation}\label{eq:closeq2}
  {\|u_h -I_h(u)\|_{h,\infty}  \leq C h^2},  
 \end{equation}
where $C$ is a constant  independent of $h$ and $\varepsilon$,  and 
 \[
 \|u_h -I_h(u)\|_{h,\infty}=\max\{|u_h(x_j)-u(x_j)| : \, x_j \in \Omega, \ x_j -\text{mesh node}\}.
 \] 
 This is  known as {\it the closeness property} of the discrete solution. 
 
 The goal of this paper is to show that even though we consider the  trial space to be a $C^0-P^1$ space, by  choosing a special test space, we can improve the closeness property \eqref{eq:closeq2}. Under the right relation between  $h$ and $\varepsilon$,  we can obtain   order  $\mathcal{O}(h^n)$ for the discrete infinity error. 
 
\section{BUPG with higher degree polynomial  bubble functions} \label{sec:BnUPG} 
In this section, we present an abstract  generalization of  the result in  Theorem \ref {th:T}.  By using  special bubble functions of degree $n\geq 2$,  that are related to  the exponential  bubble $B^e$  and  have  certain properties, we show that,  for any $n\geq 2$,  we can recover $\mathcal{O}(h^n)$   closeness property for the BUPG method. 

 \begin{lemma}\label{lemma1}
    Let f $\in C^{n-1}([0,1])$, let $B$ be a bubble function defined on $[0,h]$. Define $D(x):= B^e(x) - B(x)$,  where $D$ can be written as $D(x) = E_1(x) + E_2(x) $ with  $E_1$ and $E_2$ satisfying the following assumptions. 
    \begin{itemize}
        \item  [${\bf (A_1)}$] The rescaled function $t\to E_1(ht), t \in [0, 1]$ is a continuous function  independent of $h$. 
        \item   [${\bf (A_2)}$] For every polynomial $p$ of degree at most $n-2$, we have 
        \[
        \int_0^h p(x)  E_1(x) \, dx = 0
        \]
        \item    [${\bf (A_3)}$] There exists a constant $C_n$ depending only on $n$ such that
        \[
        \int_0^h \lvert E_2(x) \rvert dx \leq  C_n\varepsilon.
        \]
    \end{itemize}
    Then,
    \[
     \lvert (f,B^e_i - B_i) \lvert \leq   C_n \varepsilon \lVert f \rVert_\infty +  \tilde{C}_n h^n   \lVert f^{(n-1)} \rVert_\infty,
    \]
    where  $\tilde{C}_n$  depends only on $n$.
\end{lemma}
\begin{proof}
To estimate the inner product, we write
\[
\begin{aligned}
(f,B^e_i(x) - B_i(x)) & = \int_0^h f(x+x_{i-1}) D(x) dx \\ 
&= \int_0^h f(x+x_{i-1}) E_1(x) dx +  \int_0^h f(x+x_{i-1}) E_2(x) dx.
\end{aligned}
\]
We approximate the absolute value of each integral separately. Using  ${\bf (A_3)}$, we have 
\[
\left |  \int_0^h f(x+x_{i-1}) E_2(x)  dx \right | \leq \lVert f \rVert_\infty \int_0^h\lvert E_2(x) \rvert dx \leq  C_n\lVert f \rVert_\infty \varepsilon.
\]
To estimate the second integral, we define $Q_0(t) = E_1(ht)$, and \\ $Q_j(t) = \displaystyle\int_0^t Q_{j-1}(s) ds$. We have that  $Q_j(0) = 0$ for all $j = 1 , ...,n-1$. By Cauchy's formula for repeated integration 
\begin{align*}
    Q_j(1) &= \frac{1}{(j-1)!} \int_0^1 (1-s)^{j-1} Q_0(s) ds = \frac{1}{(j-1)!} \int_0^1 (1-s)^{j-1} E_1(hs)  ds,
\end{align*}
by substituting $x = hs$, and by using  that $(1-\frac{x}{h})^{j-1}$ is a polynomial of degree at most $n-2$, by ${\bf (A_2)}$, we get 
\[
Q_j(1) = \frac{1}{(j-1)! h} \int_0^h \left (1-\frac{x}{h}\right )^{j-1} E_1(x)  dx = 0.
\]
Thus, we have that  $Q_j(0) =Q_j(1) = 0$, for $j = 1,...,n-1$. By substituting  $x = ht$,  and by integrating by parts $n-1$ times,  we obtain 
\[
\begin{aligned}
    \int_0^h f(x + x_{i-1}) E_1(x) dx & = h\int_0^1 f(ht + x_{i-1}) E_1(ht) dt \\ &= (-1)^{n-1}h^n  \int_0^1 f^{(n-1)}(ht+x_{i-1}) Q_{n-1}(t) dt.
\end{aligned}
\]
Therefore, we get 
\begin{align*}
    \left | \int_0^h f(x + x_{i-1}) E_1(x) dx  \right | \leq   h^n \lVert f^{(n-1)} \rVert_\infty \int_0^1 \lvert Q_{n-1}(t) \rvert dt.
\end{align*}
Next, we define $\tilde{C}_n := \displaystyle \int_0^1 \lvert Q_{n-1}(t) \rvert \, dt$, and note  that $\tilde{C}_n$ depends only on $n$ since $Q_0(t) = E_1(ht)$ is independent   of $h$. Therefore, we have 
\[
\begin{aligned}
    \big\lvert (f,B^e_i - B_i) \big\rvert  & \leq \Big\lvert \int_0^h f(x+x_{i-1}) E_1(x) dx \Big\rvert +  \Big\lvert \int_0^h f(x+x_{i-1}) E_2(x) dx \Big\rvert \\ &\ \leq C_n \varepsilon \lVert f \rVert_\infty +  \tilde{C}_n h^n   \lVert f^{(n-1)} \rVert_\infty.
\end{aligned}
\]
\end{proof}
Next, we present the main approximation result for  the special BUPG approximation.
\begin{theorem}\label{theoremM}
    Let $f \in C^{n-1}([0,1])$ and let $u_h = \sum_{i=1}^{N-1} u_i \varphi_i$ be the solution of the BUPG discretization with the bubble function $B$ satisfying the assumptions of Lemma \ref{lemma1}. In addition, assume that $B$ has the same average as the exponential bubble $B^e$, i.e., 
  $ b= \frac{1}{h}\,  \int_0^{h} B(x)\, dx = \frac{1}{2}\left (\coth(h/2\varepsilon) -  \frac{2\varepsilon}{h} \right )$.
Then,  for a given $\varepsilon >0$ and  a mesh size $h$ satisfying $e^{-\frac{h}{\varepsilon}} \leq h$, we have
    \[
    \max_{j=1,..,N-1} |u(x_j) - u_j| \leq C_n \varepsilon \lVert f \rVert_\infty + \tilde{C}_n h^n   \lVert f^{(n-1)} \rVert_\infty,
    \]
    where $C_n$ and $\tilde{C}_n$ are constants  depending only on n.
\end{theorem}
\begin{proof}
    The proof is based on Lemma \ref{lemma1} and similar arguments used  for  the proof of Theorem \ref{th:T}. 
For completeness, we include the main steps. 
By using Theorem \ref{uFE}, Theorem \ref{th:InvMfe}, and Remark \ref{re:magicB}, we have that  the vectors $U_e=[u(x_1),\cdots u(x_{N-1})]^T$ and $U_B=[u_1,\cdots, u_{N-1}]^T$  satisfy 
\[
U_e= G^m\, \tildeu{f}^e, \and \ \ U_B= G^m\, \tildeu{f}^B,
\]
 where 
 \[
 \begin{aligned}
 \tildeu{f}^e &=[(f,\varphi_1 +(B^e_1-B^e_2)), \cdots, (f,\varphi_{N-1} + (B^e_{N-1}-B^e_N)) ]^T,   \\
 \tildeu{f}^B &=[(f,\varphi_1 +(B_1-B_2)), \cdots, (f,\varphi_{N-1} + (B_{N-1}-B_N)) ]^T, \ \text{and} 
 \end{aligned}
 \]
 $G^m$ is the Green matrix defined in \eqref{eq:Gm}.
 Thus, for $j=1,2,\cdots, N-1$, we have 
 \[
 u(x_j)-u_j = \sum_{i=1}^{N-1} G(x_j,x_i) \left (f, B^e_i-B_i -(B^e_{i+1}-B_{i+1}) \right ).
 \]
 By introducing the notation $B^d_i:=B^e_i-B_i$, $i=1,2,\cdots, N$ we have
 \[
 u(x_j)-u_j = \sum_{i=1}^{N-1} G(x_j,x_i) \left (f, B^d_i-B^d_{i+1}  \right ).
 \] 

 Next, we estimate  $u(x_j)-u_j $.
 First, by using summation by parts with respect to the $i$-index, we have 
\begin{equation}\label{eq:dif1}
 u(x_j)-u_j = \sum_{i=1}^{N} \left ( G(x_j,x_i)  -G(x_j,x_{i-1})  \right )\,  (f, B^d_i ),
 \end{equation}
 
where 
\[
G(x_j,x_0) =G(x_j,x_N) =0, \ \text{for}\  j=1,2,\cdots, N-1.
\] 
 For a fixed  $j$, where $j=1,2,\cdots, N-1$, 
using  that for any  fixed $x\in (0, 1)$, the function
\[
s\, \to G(x,s), \ s\in [0, 1],
\]
is increasing on $[0, x]$, and decreasing on $[x, 1]$, we obtain 
\[ 
| G(x_j,x_i)  -G(x_j,x_{i-1})| <
 \begin{cases} 1 , & \text{for} \  i=1 \ \text{or} \ i=j+1,\\ 
 e^{-\frac{h}{\varepsilon}} ,&  \text{for} \   i \neq 1\  \text{and} \ i \neq j+1.
 \end{cases}
 \]
 Consequently, from \eqref{eq:dif1}, we have
 \[
 \begin{aligned}
  |u(x_j)-u_j| & \leq  |(f, B^d_1)| + |(f, B^d_{j+1})| +  \sum_{ i \neq 1, i \neq j+1}  e^{-\frac{h}{\varepsilon}}\, 
   |(f, B^d_i )| \\
   & \leq  \max_{i=\overline{1,N}}\,  |(f, B^d_i )|  \left (2+ (N-2) e^{-\frac{h}{\varepsilon}}\right ).
   \end{aligned}
 \]
 By using the assumption  $e^{-\frac{h}{\varepsilon}} \leq h =1/N$, we obtain 

    \[
    |u(x_j) - u_j| \leq 3  \max_{i=1,...,N-1} |(f,B_i^d)|. 
    \]
    Then,  by Lemma \ref{lemma1}, we get 
    \[
    \max_{j=1,..,N-1} |u(x_j) - u_j|\leq 3C_n \varepsilon \lVert f \rVert_\infty +  3\tilde{C}_n h^n   \lVert f^{(n-1)} \rVert_\infty. 
    \]
    Absorbing the factor 3 into the constants gives the desired estimate.
\end{proof}
\begin{remark}\label{rem:Ohn}
We note that  for $n\geq 2$ and $\varepsilon  \leq  h^n$, we have $\varepsilon  \leq  h^2$, and  the hypothesis  $e^{-\frac{h}{\varepsilon}} \leq h$ is satisfied.  
 Thus, as a direct consequence of the Theorem \ref{theoremM}, we obtain that, for $f \in C^{n-1}([0,1])$,  the solution $u_h$ of the bubble UPG method, with the generating bubble $B$  satisfying Lemma \ref{lemma1}, has the closeness  property,  
  \begin{equation}\label{eq:closeBn}
  {\|u_h -I_h(u)\|_{h,\infty}  \leq C h^n}. 
 \end{equation}
\end{remark}
\section{Constructing Special Bubble Functions of Degree $n$.}\label{sec:BnConstruct}

From section \ref{sec:Exponential-Bubbles},  we have that   the exponential bubble UPG recovers the exact solution at the nodes. However,  for $\varepsilon \ll h$, a direct implementation of this method has   difficulties with approximating  the components of the dual vector. 
Therefore, we are interested in  approximating the exponential bubble $B^e$ with polynomial bubbles that lead to a better approximation of the dual vectors associated with polynomial type generating bubble. In this section, we introduce special projections of $B^e$ onto bubble polynomial space of degree $n$, for any integer $n\geq 2$.

\subsection{ A projection operator for building special polynomial bubbles}
It is well known that the Jacobi polynomials $P_n^{(\alpha,\beta)}(x)$ are defined on the interval $[-1,1]$.  Also, $P_0^{(\alpha,\beta)},P_1^{(\alpha,\beta)},\cdots ,P_n^{(\alpha,\beta)}$  is the basis of the space of polynomials of degree $n$ or less, on $[-1,1]$.  This basis is an orthogonal basis with respect to the weighted inner product
\[
(f,g)_w = \int_{-1}^1 w(x) f(x)g(x) dx
\]
where $w(x) = (1-x)^\alpha (1+x)^\beta$.\\

Given $n \geq 2$  and $h \in (0,1)$,  let $\mathbb{P}_{n-2}$ be the space of polynomials of degree at most $n-2$ equipped with the weighted inner product 
\[
(p,q)_w = \int_{0}^h  x(h-x) p(x)q(x) dx,  \quad p,q \in \mathbb{P}_{n-2}.
\]
Therefore, the Jacobi polynomials $\{ \pi_i(x):=P_i^{(1,1)}(\frac{2x}{h}-1) \}_{i = 0}^{n-2}$ form an orthogonal basis for $\mathbb{P}_{n-2}$ on $[0, h]$. \\\\
Define the space of polynomial bubble functions of degree $n$ on $[0,h]$ as 
\[
\mathcal{B}_n :=  \{ x(h-x) p(x) : p(x) \in \mathbb{P}_{n-2}([0,h]) \}.
\]
By using the properties of the  Jacobi polynomials $\{ \pi_i(x)\}_{i = 0}^{n-2}$, it is easy to  check that   $\{ x(h-x)\pi_i(x) \}_{i=0}^{n-2}$ is a basis for $\mathcal{B}_n$. Define $M_n:L^2(0,h) \rightarrow \mathcal{B}_n$  by
    \[
    M_nf (x)  = x(h-x)\sum_{j=0}^{n-2}\lambda_j(f) \pi_j(x), \text{ where } \lambda_j(f) = \frac{(f,\pi_j)_{L^2}}{(\pi_j,\pi_j)_w}.
    \]
    It is easy to check  that $M_n$ is a  linear projection. In addition, we have  the following properties. 
   
\begin{prop}\label{proposition1}
    Given $n\geq 2$ and $h \in (0,1)$, the following statements hold.
    \begin{enumerate}
        \item  [P1)] The moments of $M_nf$ agree with the moments  of  $f$ up to degree $n-2$. In other words,
    \[
    \int_0^h f(x) p(x)dx = \int_0^h M_nf(x) p(x) dx, \quad \forall p \in \mathbb{P}_{n-2}.
    \]
     \item  [P2)] The average of $M_n\, f$ agrees with  the average of $f$. In other words,
    \[
   \frac{1}{h} \int_0^h f(x) dx =  \frac{1}{h} \int_0^h M_n f(x) dx.
    \]

    \item   [ P3)] The operator $M_n$ is continuous with respect to the $L^1$ norm. That is, for $f \in L^1[0,h]$, we have 
   \begin{equation}\label{MnBounded}
    \lVert M_n\, f  \rVert_1 \leq L_1 \lVert f \rVert_1.
    \end{equation}
    Moreover, $L_1$ depends only on $n$. In other words, $\lVert M_n \rVert_{L^1 \rightarrow L^1}$ has an upper bound depending only on $n$.
    \end{enumerate}
   \end{prop} 
    \begin{proof}
        For P1), it's enough to show the equality for $p(x) = \pi_i$ where \\ $i = 0,\cdots, n-2$. Then, we have 
    \begin{align*}
        \int_0^h  M_n f(x) \pi_i(x) dx &=  \sum_{j=0}^{n-2} \lambda_j(f)\int_0^h x(h-x) \pi_i(x) \pi_j(x)dx \\ & = \sum_{j=0}^{n-2} \lambda_j(f) (\pi_i,\pi_j)_w 
        =  (f,\pi_i)_{L^2} = \int_0^hf(x) \pi_i(x) dx.
    \end{align*}
    P2) follows from P1) by taking $p(x)=1/h$. 
    To prove P3),  first observe that $\pi_j$ is the shifted Jacobi polynomial $P_j^{(1,1)}$. Therefore, 
    \[
    S_j:= \sup_{[0,h]} |\pi_j(x)| = \sup_{[-1,1]} |P_j^{(1,1)}(x)| 
    \]
    is independent of $h$. Thus,
     \begin{align*}
        (f,\pi_j)_{L^2} \leq \int_0^h |f(x) \pi_j(x)| dx \leq S_j \lVert f\rVert_1.
    \end{align*}
    
 In addition, since $\pi_j (hx) = P_j^{(1,1)}(2x-1)$,  we have   
    \[
    (\pi_j,\pi_j)_w = \int_0^h x(h-x) \pi_j^2(x) dx = h^3 \int_{0}^1 t(1-t) \big(P_j^{(1,1)}(2t-1)\big)^2 dt = h^3 d_j
    \]
    where $d_j = \int_{0}^1 t(1-t) \big(P_j^{(1,1)}(2t-1)\big)^2 dt$ is independent of $h$. This means $|\lambda_j(f)| \leq \frac{S_j }{h^3 d_j}\lVert f \rVert_1$. Therefore, we get 
    \begin{align*}
        \lVert M_n f (x)\rVert_1 &  \leq  \int_0^h|x(h-x)\sum_{j=0}^{n-2}\lambda_j(f) \pi_j(x)|\, dx \\ & \leq \frac{h^3}{6} \sum_{j=0}^{n-2} \frac{S_j^2 }{h^3 d_j}\lVert f \rVert_1 =\frac{1}{6} \sum_{j=0}^{n-2} \frac{S_j^2 }{ d_j}\lVert f \rVert_1. 
    \end{align*}
    We may choose $L_1$ to be $\displaystyle \frac{1}{6}\sum_{j=0}^{n-2} \frac{S_j^2 }{ d_j} $ which depends only on $n$.    
    \end{proof}

\subsection{Spaces of Polynomial Bubble Functions of Degree $n$}
By using the projection operator $M_n$ defined in the previous section, we introduce two  families  of polynomial bubble functions of degree $n\geq2$ that approximate well $B^e$ and lead to new families of bubble UPG methods. 

For the first  family of polynomial bubble functions, we define the bubble function $B_e^n : [0,h] \rightarrow \mathbb{R}$ to be the $M_n$ projection of $B^e$ on the space $\mathcal{B}_n$. More precisely,  
 \begin{equation}\label{eq:Bn}
 B_e^n(x):=M_nB^e (x)= x(h-x)\sum_{j=0}^{n-2}a_j \pi_j(x), \ \text{ with} 
\end{equation}
\[
a_j=\frac{\displaystyle\int_0^h B^e(x)\pi_j(x)dx}{\displaystyle\int_0^h x(h-x)\pi_j(x)^2dx},
\]
where $\pi_j$ is the degree-j shifted Jacobi polynomial $P_j^{(1,1)}(\frac{2x}{h}-1)$. 
By Proposition \ref{proposition1}, the average of $B^n_e$ is the same as the average of $B^e$.

To introduce a second family of polynomial bubble functions of degree $n\geq2$,  first we  define $B^e_{\lim}$ by 
\[
B^e_{\lim}(x) =\lim_{\varepsilon / h \rightarrow 0} B^e(x) = 1-\frac{x}{h}. 
\]
Next, for any  parameter $\beta >0$, we define $B^n_{\lim}$ to be  $\beta M_n(B^e_{\lim})$, i.e., 
 \begin{equation}\label{eq:BnLim}
B_{\lim}^n (x) = \beta \,x(h-x)\sum_{j=0}^{n-2}a_j^0 \pi_j(x),\ \text{ where }
\end{equation}
\[
 a_j^0=\frac{\displaystyle\int_0^h (1-\frac{x}{h})\pi_j(x)dx}{\displaystyle\int_0^h x(h-x)\pi_j(x)^2dx} =
 \lim_{\varepsilon / h \rightarrow 0} a_j.
\]

By using   Proposition \ref{proposition1} again,  we get that  the average of $B_{\lim}^n$ is the same  as the average of the function  $\beta (1-\frac{x}{h})$ that  is $\frac{\beta}{2}$. We impose
\[
 \frac{ \beta}{2} = \frac{1}{h} \int_0^h B^e(x) dx  =\frac{1}{2}\left (\coth(h/2\varepsilon) -  \frac{2\varepsilon}{h} \right )
\]
to obtain 
\begin{equation}\label{sp-parameter}
   \beta = \beta_{\lim}= \coth\left(\frac{h}{2 \varepsilon}\right) - \frac{2\varepsilon}{h}.
\end{equation}

We conclude this section by noting that the average of the each newly introduced bubble function  is the same as the average of $B^e$.
\begin{remark} \label{rem:averageB} For any $n\ge2$, and  $\beta=\beta_{\lim}$, we have 
\[
\begin{aligned}
\frac{1}{h} \int_0^h B^n_e (x) dx & = \frac{1}{h} \int_0^h B_{\lim}^n (x)\, dx=   \frac{1}{h} \int_0^h B^e(x) dx  
\\ & =\frac{1}{2}\left (\coth(h/2\varepsilon) -  \frac{2\varepsilon}{h} \right ).
\end{aligned}
\] 
\end{remark} 

\begin{figure}[htbp]
    \begin{minipage}{0.32\textwidth}
        \centering
        \includegraphics[width=\linewidth]{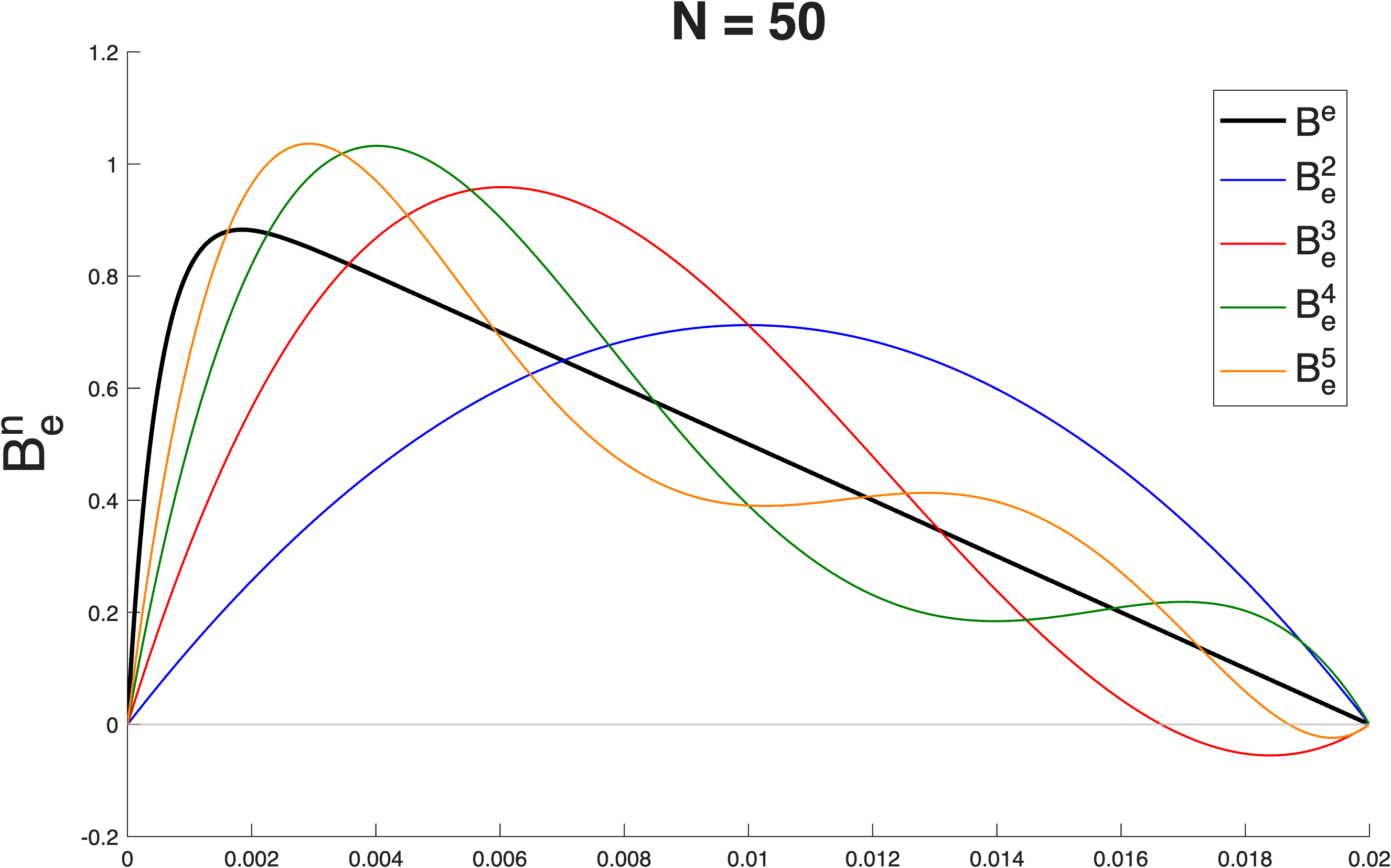}
    \end{minipage}\hfill
    \begin{minipage}{0.32\textwidth}
        \centering
        \includegraphics[width=\linewidth]{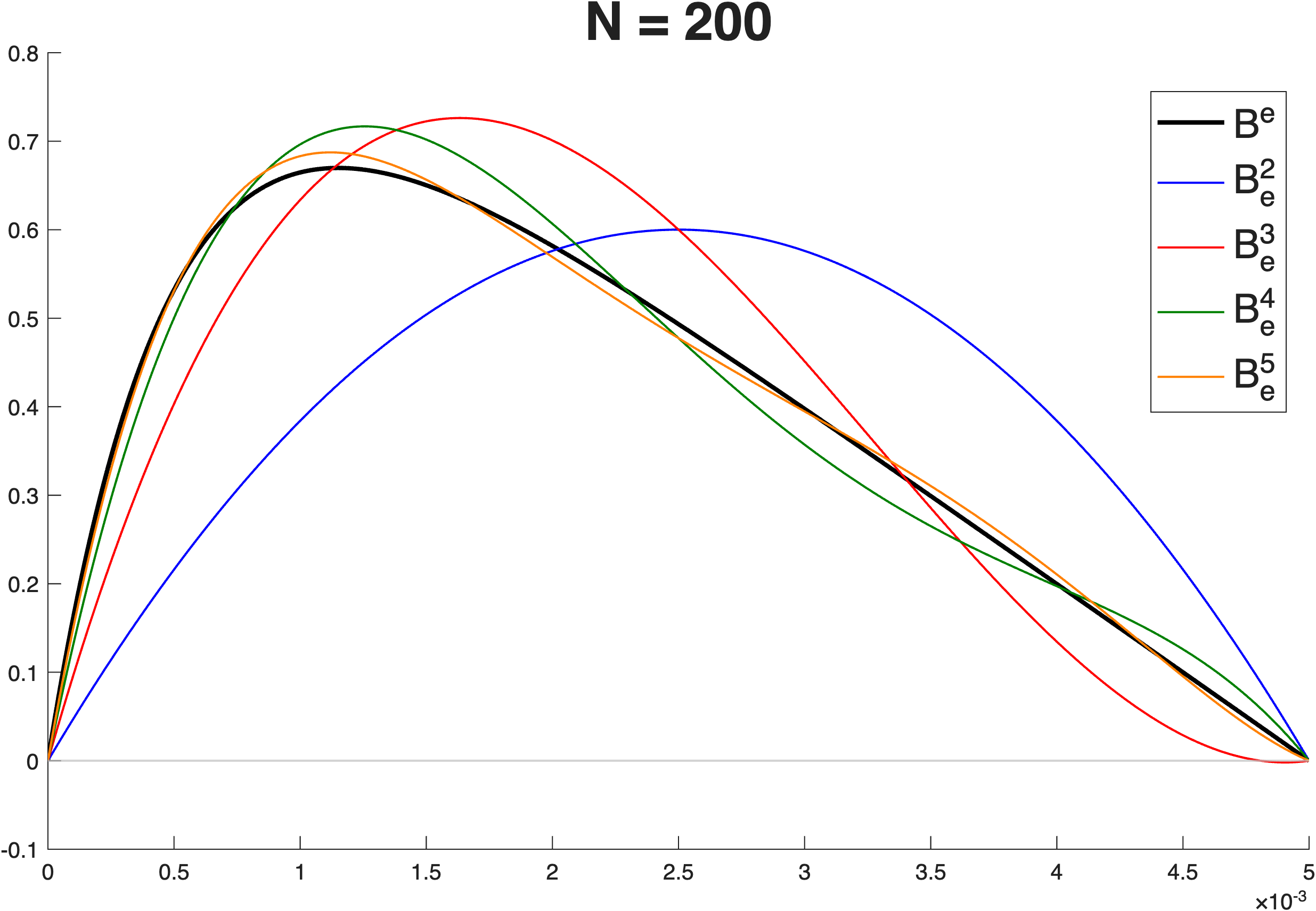}
    \end{minipage}\hfill
    \begin{minipage}{0.32\textwidth}
        \centering
        \includegraphics[width=\linewidth]{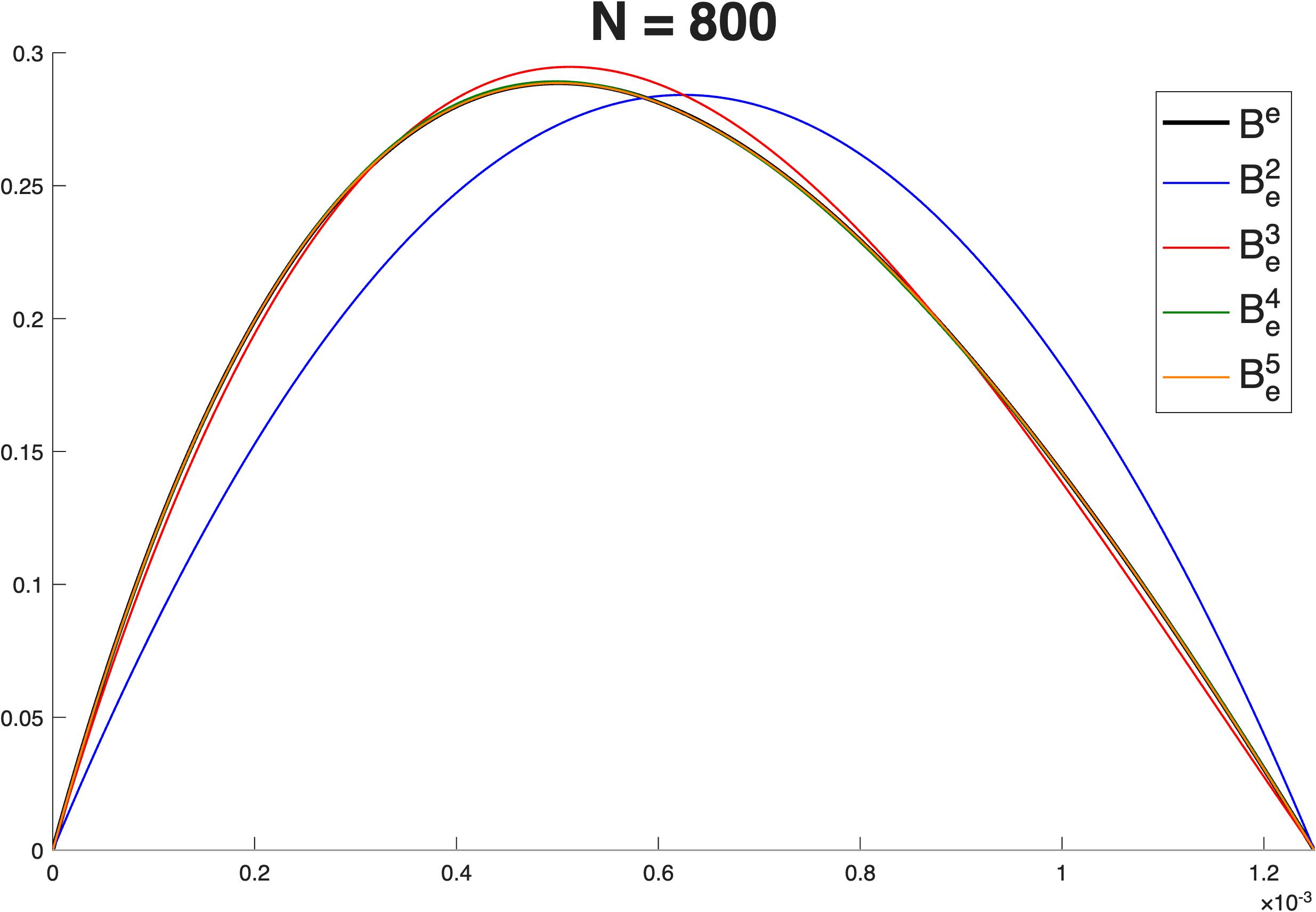}
    \end{minipage}
    
    \vspace{0.5cm} 
    
     \begin{minipage}{0.32\textwidth}
        \centering
        \includegraphics[width=\linewidth]{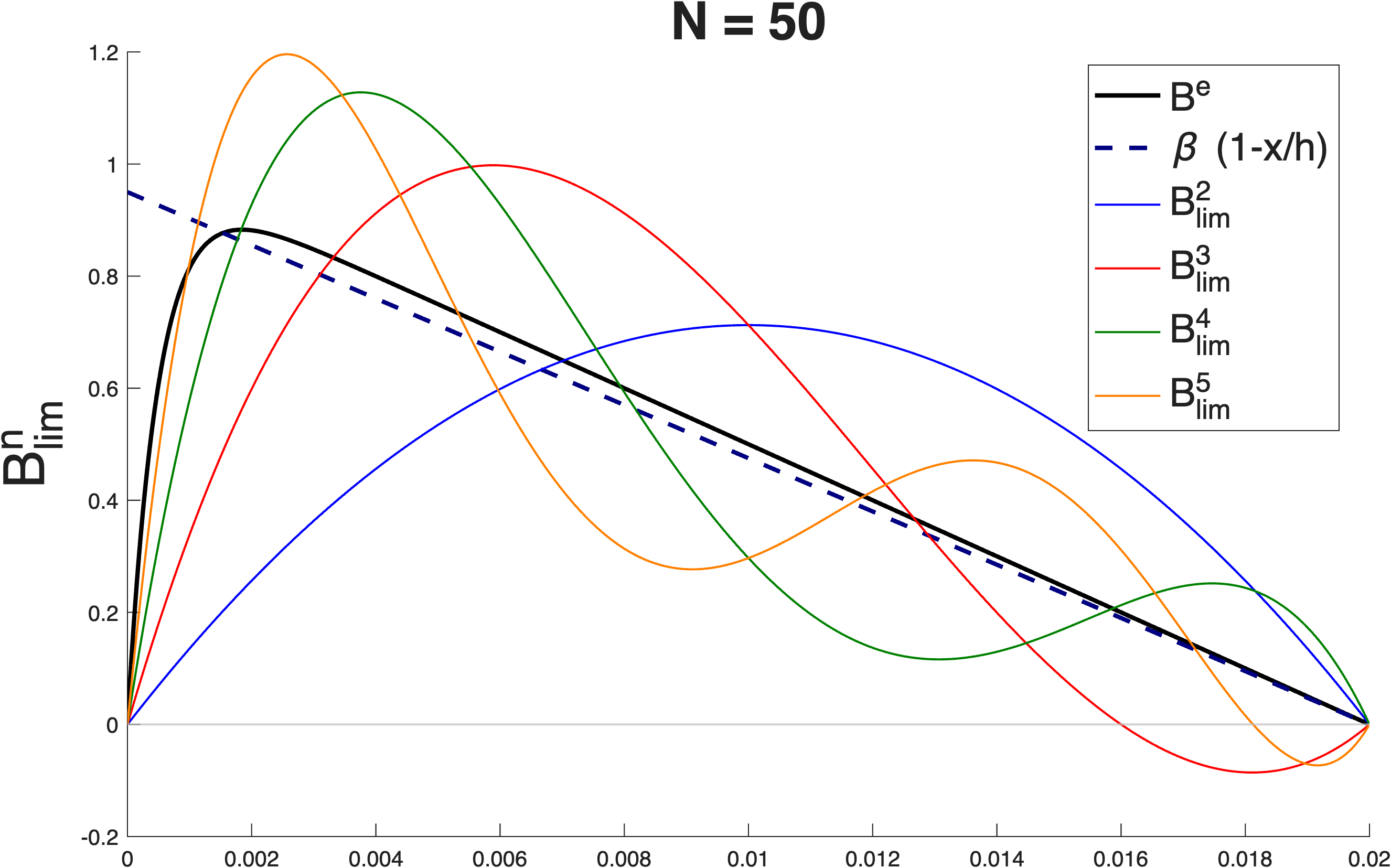}
    \end{minipage}\hfill
    \begin{minipage}{0.32\textwidth}
        \centering
        \includegraphics[width=\linewidth]{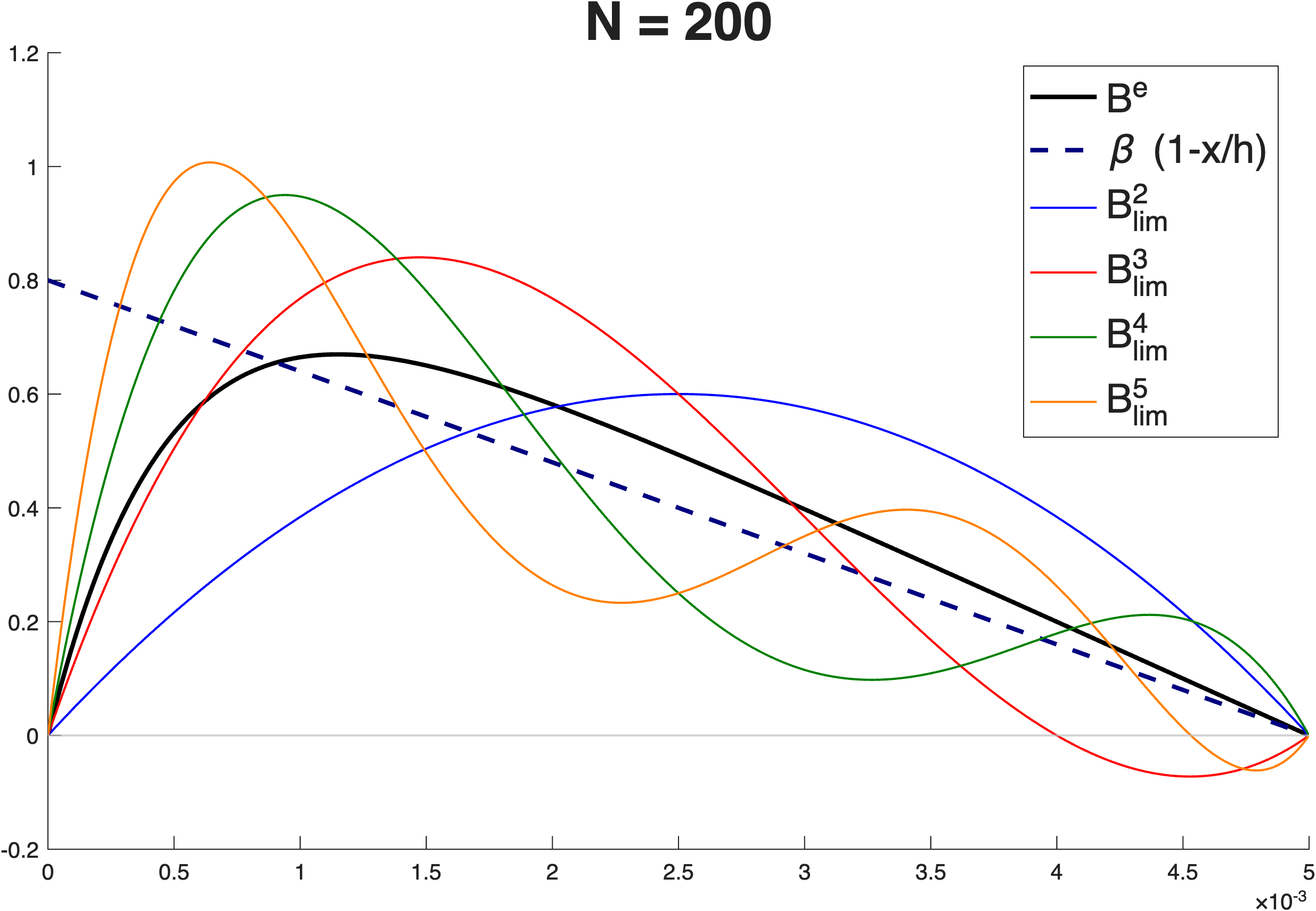}
    \end{minipage}\hfill
    \begin{minipage}{0.32\textwidth}
        \centering
        \includegraphics[width=\linewidth]{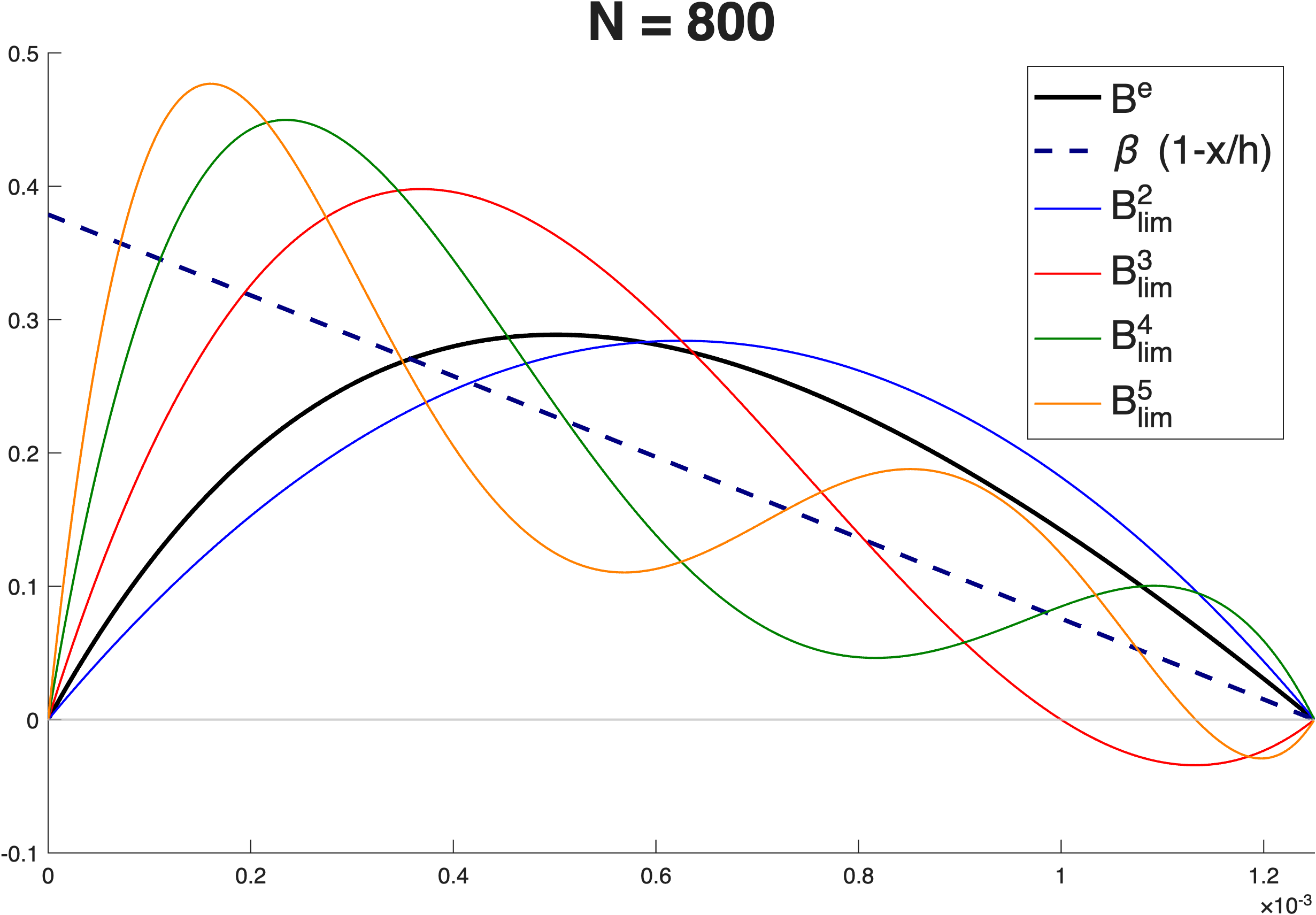}
    \end{minipage}
    
    \caption{The graphs of $B^e$, $B_e^n$ and $B_{\lim}^n$ for  $\varepsilon = 5 \times10^{-4}$.}
    \label{fig:Bns}
\end{figure}

Next, we  provide explicit formulas for the coefficients $a_j$ and $a_j^0$ that define $B_e^n$ and $B_{\lim}^n$, respectively. 

\begin{lemma}\label{lem:ajaj0Coef}
 The coefficients $a_j$ that define $B_e^n$ are given by the following formula
\[
    a_j = (-1)^j \frac{2j+3}{2h \varepsilon (j+1) } \frac{i_{j+1}(\frac{h}{2 \varepsilon})}{\sinh(\frac{h}{2\varepsilon})},
    \]
  where $i_n$ is the modified spherical Bessel function of the first kind. 
    
   The coefficients  $a_j^0$ that define $B_{\lim}^n$  are given by 
    \begin{align*}
        a^{0}_j = \lim_{\varepsilon/h\to 0} a_j= (-1)^j \frac{2j+3}{h^2(j+1)}.
    \end{align*}
    
\end{lemma}
\begin{proof}
    Define $t = \frac{2x}{h} - 1$.   Then $x  = \frac{h}{2}(t+1)$, $dx = \frac{h}{2} dt$  and $\pi_j(x) = P_j^{(1,1)} (t)$. By using the identity $P_j^{(1,1)}(t) = \frac{2}{j+2} L'_{j+1}(t)$ between the  Jacobi polynomials $P_j$ and the Legendre polynomials $L_j$, we have 
\[
 I_1 = \int_0^h \pi_j(x)B^e(x)\, dx = \frac{h}{j+2} \int_{-1}^1 \left (\frac{1-e^{-\frac{h(t+1)}{2\varepsilon}}}{1-e^{-\frac{h}{\varepsilon}}} - \frac{t+1}{2} \right ) L'_{j+1}(t)\,  dt.
\]   

By using integration by parts and  that $L_{j+1}$  is $L^2$-orthogonal on constants, we  have      
\[
\begin{aligned}
 I_1 &= -\frac{h}{(j+2)} \int_{-1}^1 \left (\frac{h}{2\varepsilon}\frac{e^{-\frac{h(t+1)}{2\varepsilon}}}{1-e^{-\frac{h}{\varepsilon}}} - \frac{1}{2}\right ) L_{j+1}(t)\,  dt 
  \\ & = -
        \frac{h^2 e^{-h/2\varepsilon}}{2\varepsilon(j+2) (1-e^{-\frac{h}{\varepsilon}})} \int_{-1}^1 e^{-\frac{ht}{2\varepsilon}}  L_{j+1}(t)\, dt 
        \\ &= -
        \frac{h^2 }{4\varepsilon(j+2) \sinh(\frac{h}{ 2 \varepsilon})} \int_{-1}^1 e^{-\frac{ht}{2\varepsilon}}  L_{j+1}(t)\, dt  = (-1)^{j} \frac{ h^2  }{2\varepsilon(j+2) } \frac{i_{j+1}(\frac{h}{2\varepsilon})}{\sinh(\frac{h}{2 \varepsilon})}.
    \end{aligned}
    \]
For  the last equality we used the identity $\int_{-1}^1 e^{-zt} L_m(t) dt = 2 (-1)^m i_m(z)$.  Next,  by the same change of variable, we get 
    \begin{align*}
        I_2 & = \int_0^h \pi_j(x)^2 x(h-x)\, dx = -\frac{2h}{(j+2)^2} \int_{-1}^1 \frac{h^2}{4}(t+1) (t-1) L'^2_{j+1}(t) \, dt
        \\ &=   \frac{h^3}{2(j+2)^2} \int_{-1}^1(1-t^2)  L'^2_{j+1}(t)\,  dt
        =  \frac{h^3}{2(j+2)^2} \frac{2(j+1)(j+2)}{2j+3}
        \\ &= \frac{h^3(j+1)}{(j+2)(2j+3)},
    \end{align*}
 where for the third identity we used the Legendre identity,  
\[
\int_{-1}^1(1-t^2) (L'_m(t))^2\, dt = \frac{2m(m+1)}{2m+1}.
\]
Therefore, the coefficients $a_k$ become 
\[
a_j = \frac{I_1}{I_2} = (-1)^j \frac{2j+3}{2h \varepsilon (j+1) } \frac{i_{j+1}(\frac{h}{2 \varepsilon})}{\sinh(\frac{h}{2\varepsilon})}.
\]
Next,  let \(\varepsilon/h\to0\). By  using  \cite[Sec.~10.30, Eq.~10.30.4]{DLMF}
 we can show that
    \[
    \lim_{z \rightarrow \infty} z \frac{i_{m}(z)}{\sinh(z)} = 1
    \]
    for any $m \geq 1$. Therefore, we have 
    \[
    a_j^0 = \lim_{\varepsilon/h \rightarrow 0 } a_j =(-1)^j \frac{2j+3}{h^2  (j+1) } \lim_{\varepsilon/h \rightarrow 0 } \frac{h}{2\varepsilon}\, \frac{i_{j+1}(\frac{h}{2 \varepsilon})}{\sinh(\frac{h}{2\varepsilon})} = (-1)^j \frac{2j+3}{h^2  (j+1) }.
    \]
\end{proof}
Note that the graphs of $B_e^n$ and $B_{\lim}^n$ for $n=2,3,4,$ and $5$ are provided in Figure \ref{fig:Bns}.

\begin{prop}\label{prop:P2}
   Given $h \in(0,1)$ and  $n \geq2$, the bubble functions $B_e^n$ and $B_{\lim}^n$ with $\beta=\beta_{\lim}$  defined in \eqref{sp-parameter}, satisfy the assumptions of Lemma \ref{lemma1}. 
\end{prop}
\begin{proof}
    Define $L(x) := 1 - \frac{x}{h}$.  We know that $\lim_{\varepsilon/h \rightarrow 0}B^e =L$.\\
    \textbf{Case 1: $B = B_e^n$}\\
    Let $D^n(x) = B^e(x) - B_e^n(x) = B^e(x) - M_nB^e(x)$ and 
    \[
    E^n_1(x) = \lim_{\varepsilon / h \rightarrow 0} (B^e(x)-B_e^n(x)) =\lim_{\varepsilon / h \rightarrow 0} (B^e(x)-M_nB^e(x)) =L(x) - M_nL(x).
    \]
    Also, define 
    \begin{align*}
      E_{2}^n &= D^n - E_1^n = B^e - M_nB^e - (L - M_nL) 
      \\&=  (B^e - L) - M_n(B^e - L).
  \end{align*}
    Next, check the assumptions of the Lemma \ref{lemma1}. By proposition \ref{proposition1}, 
    \[
    \int_0^h E^n_1(x)p(x) dx = 0  \qquad \forall p \in \mathbb{P}_{n-2}
    \]
    Also,  we have 
    \begin{align*}
        E^n_1(hx) =  1-x - hx(h-hx)\sum_{j=0}^{n-2}a^0_j \pi_j(hx) = 1-x - x(1-x)\sum_{j=0}^{n-2}h^2a_j^0 \pi_j(xh). 
    \end{align*}
   We have $\pi_j(xh) = P^{(1,1)}_j (2x-1)$, so $\pi_j(xh)$ depends only on $x$ and $j$. By substituting $x=ht$, we get 
  \begin{align*}
  h^2 a_j^0 & = h^2\frac{ \displaystyle\int_0^h (1-\frac{x}{h})\pi_j(x)\, dx}{\displaystyle\int_0^h x(h-x)\pi_j(x)^2\, dx} =h^2 \frac{h \displaystyle\int_0^1 (1-t)\pi_j(ht)\, dt}{h^3\displaystyle\int_0^1 t(1-t)\pi_j(ht)^2\, dt} \\
  & = \frac{\displaystyle\int_0^1 (1-t)\pi_j(ht)\, dt}{\displaystyle\int_0^1 t(1-t)\pi_j(ht)^2\, dt}. 
  \end{align*}
  Therefore, $h^2 a_j^0$ depends only on $j$. Consequently,  $E_1^n(xh)$ depends only on $x$ and $n$.\\
It remains to check the integral condition for $E_2^n$. By using the estimate \eqref{MnBounded}, we get 
 \[
  \begin{aligned}
      \int_0^h \lvert E^n_2(x) \rvert \, dx &  \leq \int_0^h \lvert  B^e(x) - L(x) \rvert \, dx + \int_0^h \lvert  M_n(B^e - L)(x) \rvert \, dx \\ & \leq (1+L_1) \int_0^h \lvert  B^e(x) - L(x)\rvert \, dx.
  \end{aligned}
  \]
Then, we have
\[
  \begin{aligned}
      I: &= \int_0^h \lvert  B^e(x) - L(x)\rvert \, dx  =  \int_0^h \left |  B^e(x) - \left (1-\frac{x}{h}\right ) \right | \, dx
      \\&  =\int_0^h \left |\frac{1- e^{-\frac{x}{\varepsilon}}}{1-e^{-\frac{h}{\varepsilon}}} - 1 \right |  \, dx  
    =
      \int_0^h \frac{  e^{-\frac{x}{\varepsilon}} -e^{-\frac{h}{\varepsilon}} }{1-e^{-\frac{h}{\varepsilon}}} \, dx  
      \\ & =\frac{1}{1- e^{-h/\varepsilon}} \big[ -\varepsilon e^{-x/\varepsilon} - x e^{-h/\varepsilon}  \big]_0^h
      = 
      \frac{1}{1- e^{-h/\varepsilon}} \big[ -\varepsilon e^{-h/\varepsilon} - h e^{-h/\varepsilon}  + \varepsilon  \big] \\ &=  \varepsilon - \frac{ h e^{-h/\varepsilon} }{1- e^{-h/\varepsilon}}  \leq \varepsilon.
  \end{aligned}
  \]
  Thus, the error estimate of Theorem \ref{theoremM} holds for this case.\\
 \textbf{Case 2: $B = B_{\lim}^n$} with $\beta=\coth(\frac{h}{2\varepsilon})-\frac{2\varepsilon}{h}$. In this case, we 
  define \\ $D^{\lim}(x) = B^e(x) - B_{\lim}^n(x) = B^e - \beta M_n L$. It is easy to write $D^{\lim}$ as the sum of the  functions $E_1^{\lim}$ and $E_2^{\lim}$, where  
  \begin{align*}
      E_1^{\lim} =L - M_n L \  \text{ and }\   E_2^{\lim} = (B^e-L) + (1-\beta)M_n L.
  \end{align*}
  In Case 1,  we showed that $E_1^{\lim} = E_1^n$ satisfies the assumptions of the Lemma \ref{lemma1}. Also, we have
  \begin{align*}
      \int_0^h \lvert E_2^{\lim} (x) \rvert\, dx &\leq \int_0^h  \lvert B^e(x) - L(x) \rvert\,  dx + \lvert 1 - \beta \rvert \int_0^h \rvert M_n L(x) \rvert \, dx 
      \\&\leq I + \lvert 1 - \beta|\,  L_1 \int_0^h \rvert L(x) \rvert \,  dx  \leq \varepsilon + \frac{h}{2} |1- \beta| L_1.   \end{align*}
On the other hand  we have
\[
\begin{aligned}
h\lvert\beta-1\rvert  & \leq h \left | \coth({h}/{2\varepsilon})-1 \right | +  2 \varepsilon =h \left | \frac{2 e^{-h/\varepsilon}}{1-e^{-h/\varepsilon}}\right | + 2\varepsilon =h\left |  \frac{2}{e^{h/\varepsilon}-1}\right | + 2\varepsilon \\ 
&\leq h \left (\frac{2 \varepsilon}{h} \right )+2\varepsilon = 4 \varepsilon
\end{aligned} 
\]
where the final inequality follows from $e^x \geq 1+x$.  Therefore we have
\[
\int_0^h \lvert E_2^{\lim} (x) \rvert dx  \leq \varepsilon + \frac{h}{2} \lvert 1- \beta \rvert L_1 \leq (1 +2L_1) \varepsilon.
\]
Therefore, the error estimates of Theorem \ref{theoremM} hold in this case too.
\end{proof}

As a direct consequence of  Theorem \ref{theoremM},  Remark \ref{rem:averageB},  Proposition \ref{prop:P2}, and Remark \ref   {rem:Ohn}, we obtain the following result.
\begin{theorem}\label{th:T2}
    Let $f \in C^{n-1}([0,1])$ and let $u_h = \sum_{i=1}^{N-1} u_i \varphi_i$ be the solution of UPG with the generating bubble function  defined either by $B_e^n$  given in \eqref{eq:Bn} or by $B^n_{\lim}$  given in \eqref{eq:BnLim} with the coefficient  $\beta$ given by equation  \eqref{sp-parameter}. For a given $\varepsilon >0$ and a mesh of  size $h$ satisfying $e^{-\frac{h}{\varepsilon}} \leq h$, we have
    \[
    \max_{j=1,..,N-1} |u(x_j) - u_j| \leq C_n \varepsilon \lVert f \rVert_\infty + \tilde{C}_n h^n   \lVert f^{(n-1)} \rVert_\infty,
    \]
    where $C_n$ and $\tilde{C}_n$ are constants  depending only on n.
    
Consequently, for  $\varepsilon  \leq  h^n$, we obtain 
  \begin{equation}\label{eq:closeBn2}
  {\|I_h(u)-u_h\|_{h,\infty} = \max_{j=1,..,N-1} |u(x_j) - u_j| \leq C h^n}.   
 \end{equation}
\end{theorem}

The next result proves that the BUPG methods based on the special generating bubbles $B_e^n$ and  $B_{\lim}^n$ represent natural extensions of the special quadratic BUPG method of Section \ref{ssec:B2}. 
\begin{corollary}
Let $B^q$ be the quadratic bubble function defined in Section \ref{ssec:B2} with the special parameter $\beta =coth(\frac{h}{2\varepsilon}) - \frac{2 \varepsilon}{h}$.  Then, we have that 
\[
B^q = B_e^2 = B_{\lim}^2.
\]
\end{corollary}
\begin{proof}
For $n=2$, we have
\begin{align*}
    B_e^2(x)&=x(h-x)a_0\  \pi_0(x) = x(h-x)a_0, \ \text{ and} \\  B_{\lim}^2(x) &=\beta x(h-x)a^0_0\,  \pi_0(x) = x(h-x)a_0.
\end{align*}
By using  Lemma  \ref{lem:ajaj0Coef},  the fact that $i_1(y) = \frac{y \cosh(y) - \sinh(y)}{y^2}$,  and  $y = \frac{h}{2\varepsilon}$, we obtain
\begin{align*}
a_0 &=  
\frac{3 }{h\epsilon } \frac{i_{1}(y)}{2\sinh (y)} 
=\frac{3 }{h ({h}/{2y}) } \frac{i_{1}(y)}{2\sinh (y)}  =
\frac{3y }{h^2  } \frac{ y \cosh(y) - \sinh(y)}{y^2\sinh (y)} 
\\ &=\frac{3 }{h^2  } \left ( \frac{1}{\tanh(y)} - \frac{1}{y} \right ) 
 = \frac{3 }{h^2  } \left ( \coth (h/2\varepsilon)- \frac{2\epsilon}{h} \right ) 
= \frac{3}{h^2} \beta.
\end{align*} 
By using  Lemma \ref{lem:ajaj0Coef}, we have $a^0_0 =  \frac{3}{h^2}$ and 
\[
B_{\lim}^2(x)=\beta x(h-x)a^0_0\,  \pi_0(x) = \frac{3\beta}{h^2}x(h-x) = \frac{3 \beta_q}{h^2} x(h-x).
\]
\end{proof}


\section{Numerical Results}  \label{sec:2DB2NR} 
In this section, we  present  numerical results  for discretizing  the problem \eqref{eq:1d-model} using the  special polynomial BUPG  approximation. We implemented nine versions of the BUBG method  corresponding  to $B^e$ and  $B^n_e$,  $B^n_{\lim}$,  for  $n=2, 3, 4, 5$. Table \ref{tab:Bformulas}  gives the formulas for the bubbles $B_e^n$ and $B_{\lim}^n$ on the reference element $[0, h]$, where $t = \frac{x}{h}$, the inverse of P\'eclet number  is $\rho = \frac{2\varepsilon}{h}$ and $\beta = \coth(1/\rho)-\rho$.

\begin{table}[htbp]
    \centering
    \renewcommand{\arraystretch}{2.2}
    \begin{tabular}{|c|l|}
        \hline
        $n$ & \multicolumn{1}{c|}{$B_{\lim}^n$}\\
        \hline
        $2$ & $\displaystyle 3\beta\,\, t(1-t)$ \\
        $3$ & $\displaystyle 2\beta\, t(1-t) \big( 4 - 5t \big)$ \\
        $4$ & $\displaystyle 5\beta \, t(1-t) \big( 3 - 9t + 7t^2 \big)$ \\
        $5$ & $\displaystyle 2\beta\, t(1-t) \big( 12 - 63t + 112t^2 - 63t^3 \big)$ \\
        \hline \hline
        $n$ & \multicolumn{1}{c|}{$B_{e}^n$}\\
        \hline
        $2$ & $\displaystyle 3\beta\, t(1-t)$ \\
        $3$ & $\displaystyle B_e^2+5 \,  \left(1-3\beta\rho\right)\, t(1-t)(1-2t)$ \\
        $4$ & $\displaystyle  B_e^3+\frac{7}{4}\, \left(\beta - 5\rho + 15\beta\rho^2\right)\, t(1-t)\left[5(1-2t)^2-1 \right]$\\
        $5$ & $\displaystyle  B_e^4 + \frac{9}{4}\, \left(1-10\beta\rho+35\rho^2-105\beta\rho^3\right)\, 
        t(1-t)(1-2t)\left[7(1-2t)^2-3\right]$\\
        \hline
    \end{tabular}
    \caption{The formulas for  $B_e^n$ and $B_{\lim}^n$.}
    \label{tab:Bformulas}
\end{table}

\begin{figure}[htbp]\label{fig-2-exp}
    \centering
    \begin{minipage}{0.48 \textwidth}
        \centering
        \includegraphics[width=\linewidth]{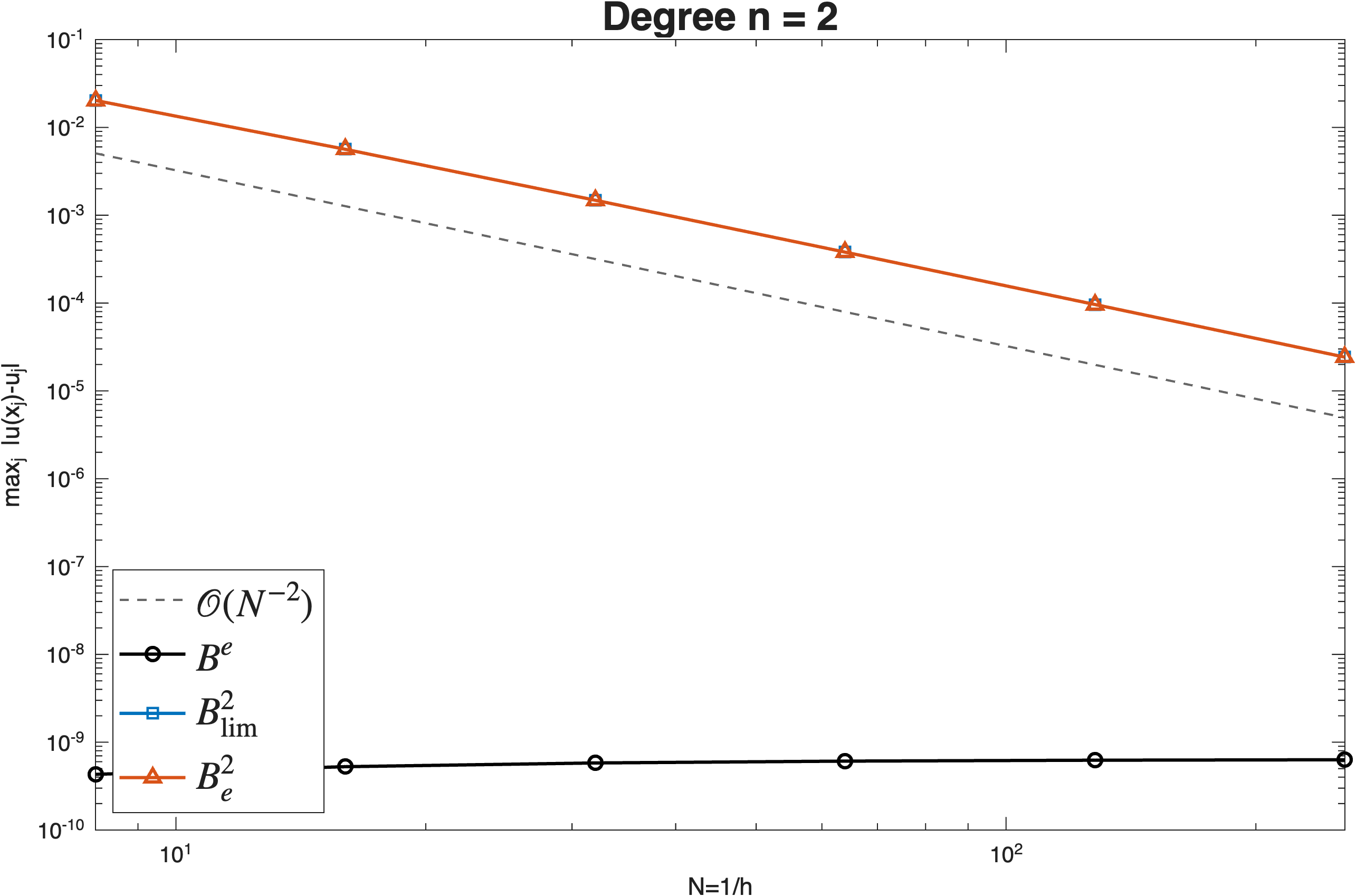}
    \end{minipage}\hspace{0.01\textwidth}
    \begin{minipage}{0.48 \textwidth}
        \centering
        \includegraphics[width=\linewidth]{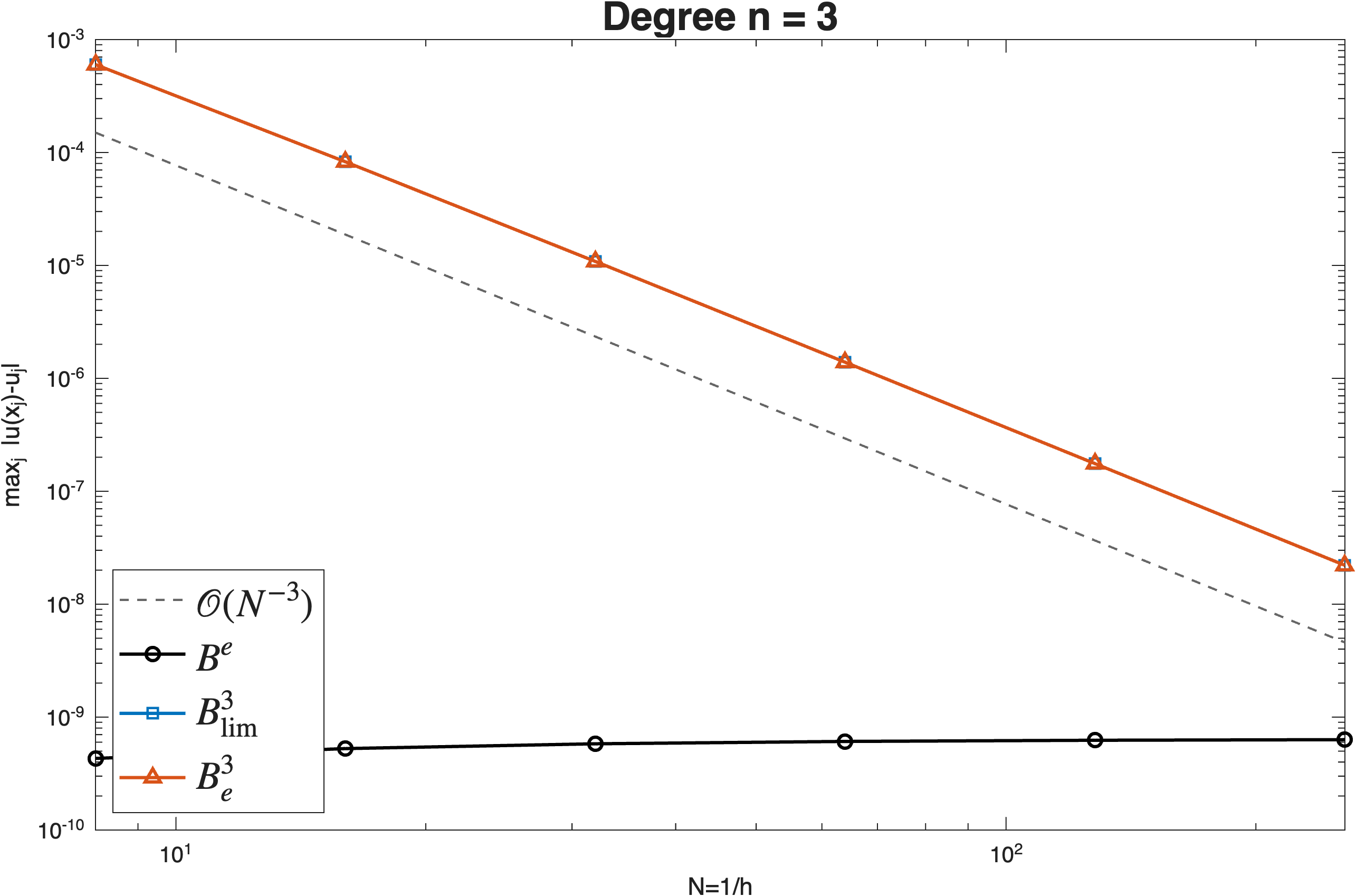}
    \end{minipage}
    \vspace{0.4 cm}
    
    \begin{minipage}{0.48 \textwidth}
        \centering
        \includegraphics[width=\linewidth]{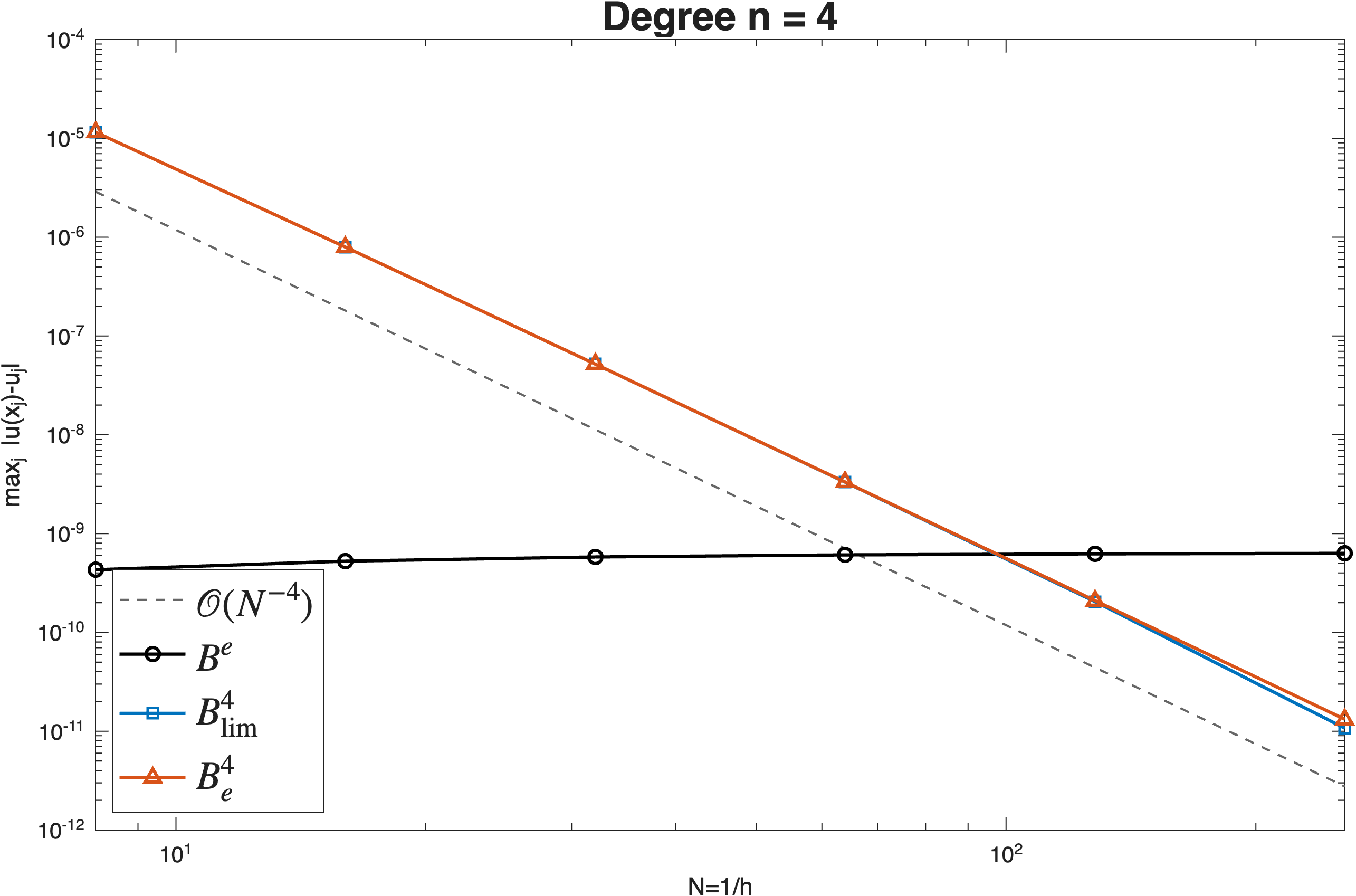}
   \end{minipage}\hspace{0.01\textwidth}
    \begin{minipage}{0.48\textwidth}
        \centering
        \includegraphics[width=\linewidth]{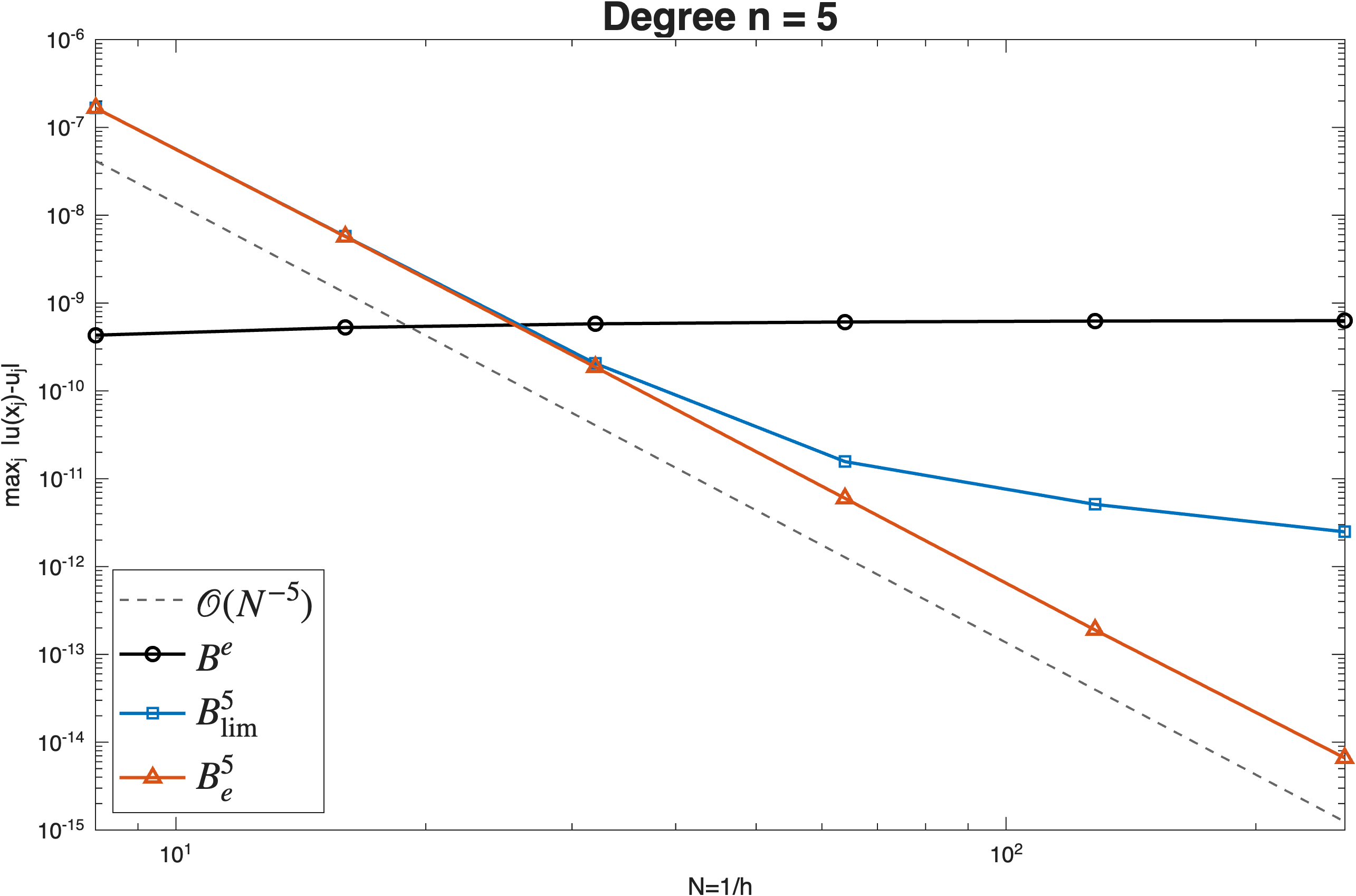}
    \end{minipage}
    \caption{Nodal errors corresponding to the bubble functions $B^e$, $B^e_n$, $B^n_{lim}$  when $\varepsilon = 10^{-10}$.}
    \label{fig:ep1e-10}
\end{figure}

\begin{figure}[htbp]\label{fig-1-exp}
    \centering
    \begin{minipage}{0.48 \textwidth}
        \centering
        \includegraphics[width=\linewidth]{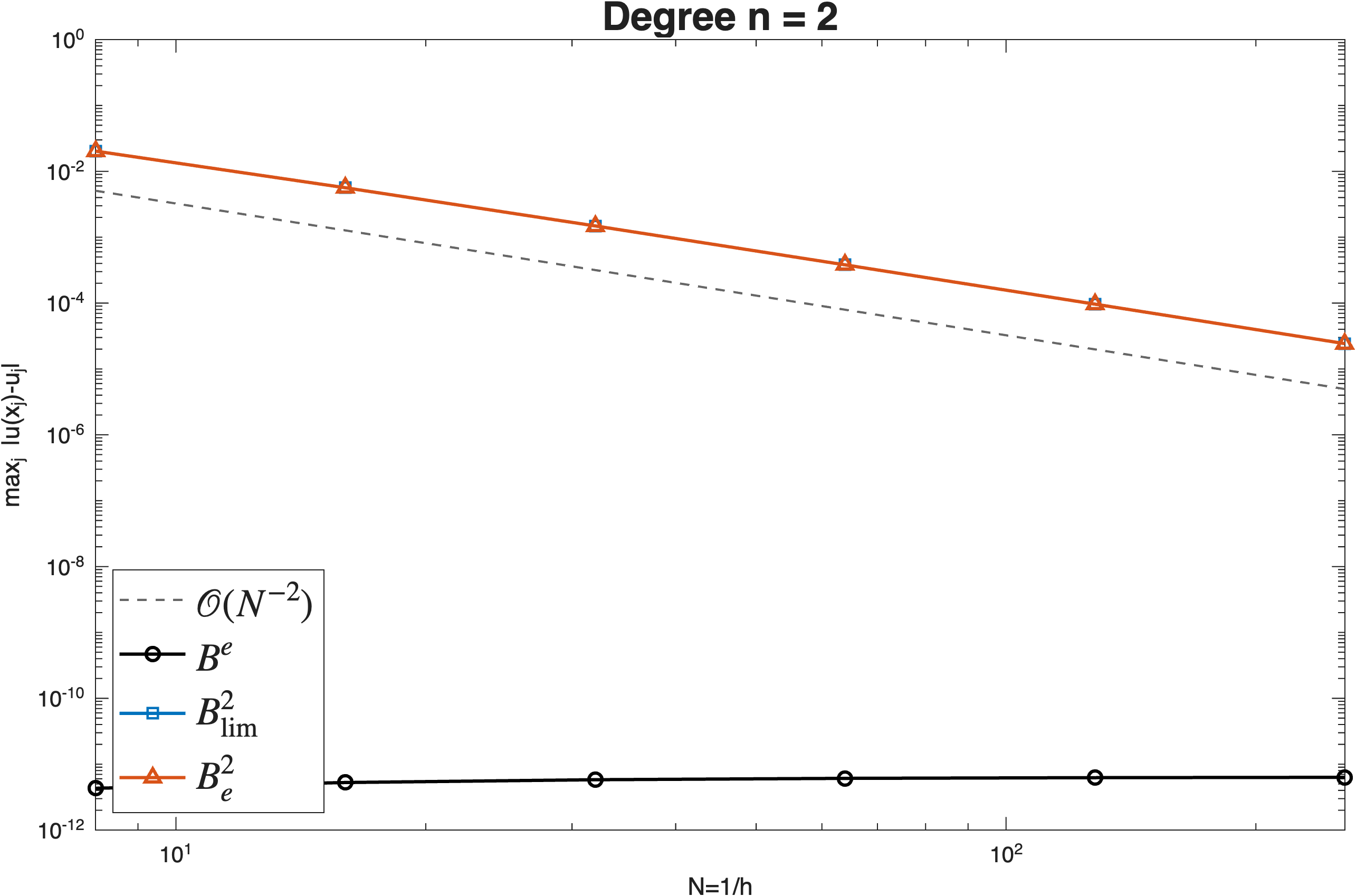}
    \end{minipage}\hspace{0.01\textwidth}
    \begin{minipage}{0.48 \textwidth}
        \centering
        \includegraphics[width=\linewidth]{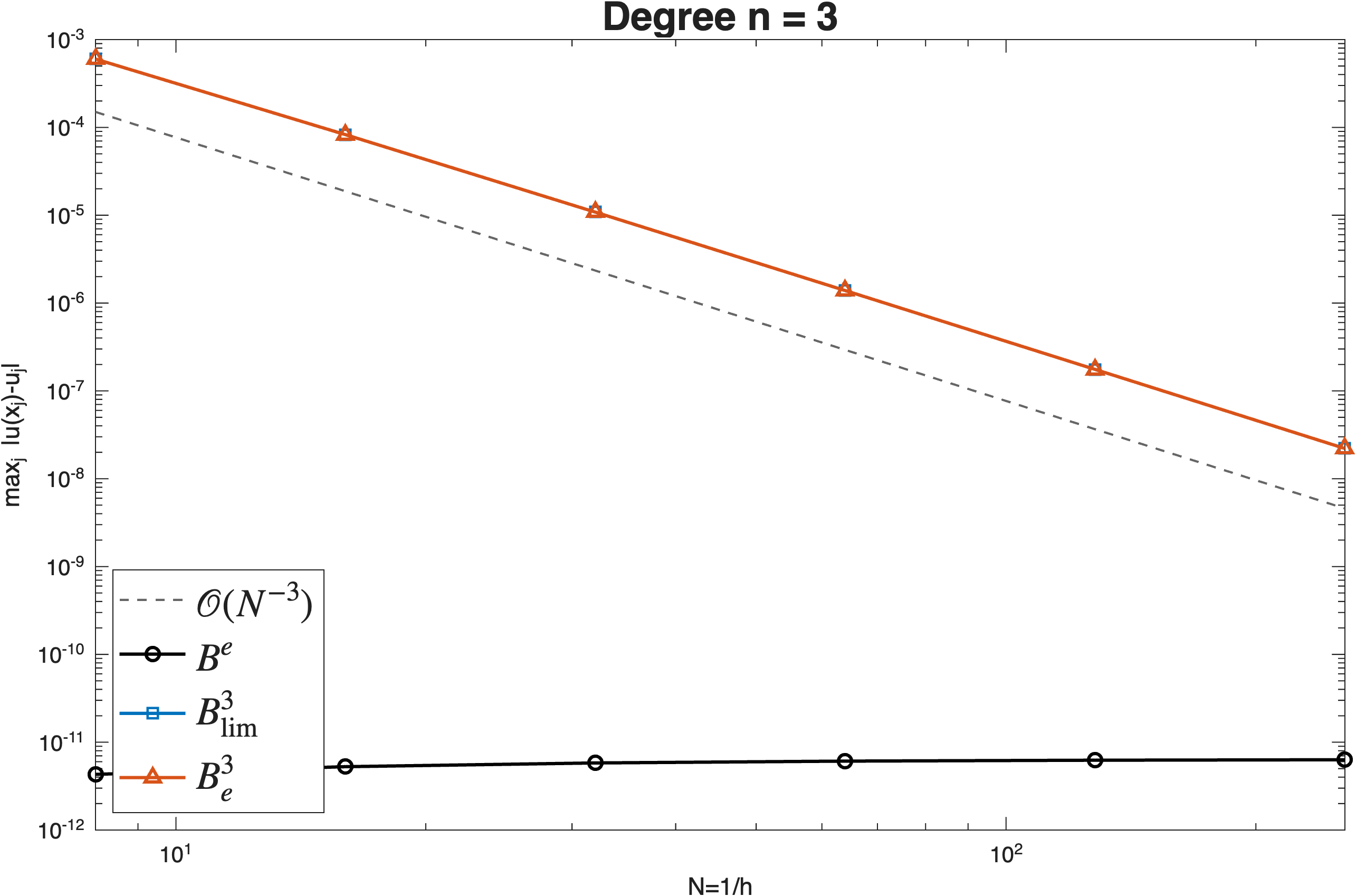}
    \end{minipage}
    \vspace{0.4 cm}
    
    \begin{minipage}{0.48 \textwidth}
        \centering
        \includegraphics[width=\linewidth]{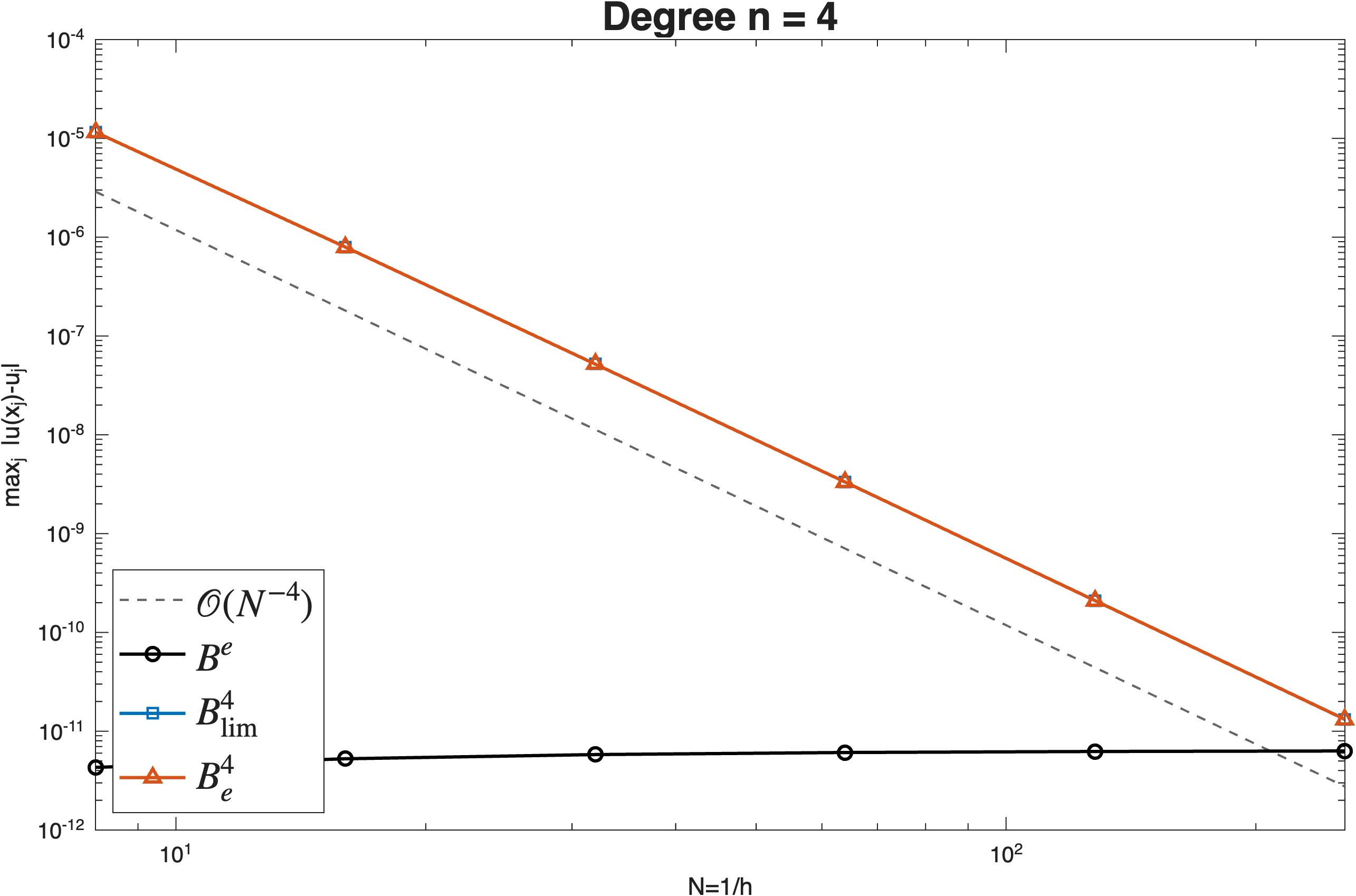}
   \end{minipage}\hspace{0.01\textwidth}
    \begin{minipage}{0.48\textwidth}
        \centering
        \includegraphics[width=\linewidth]{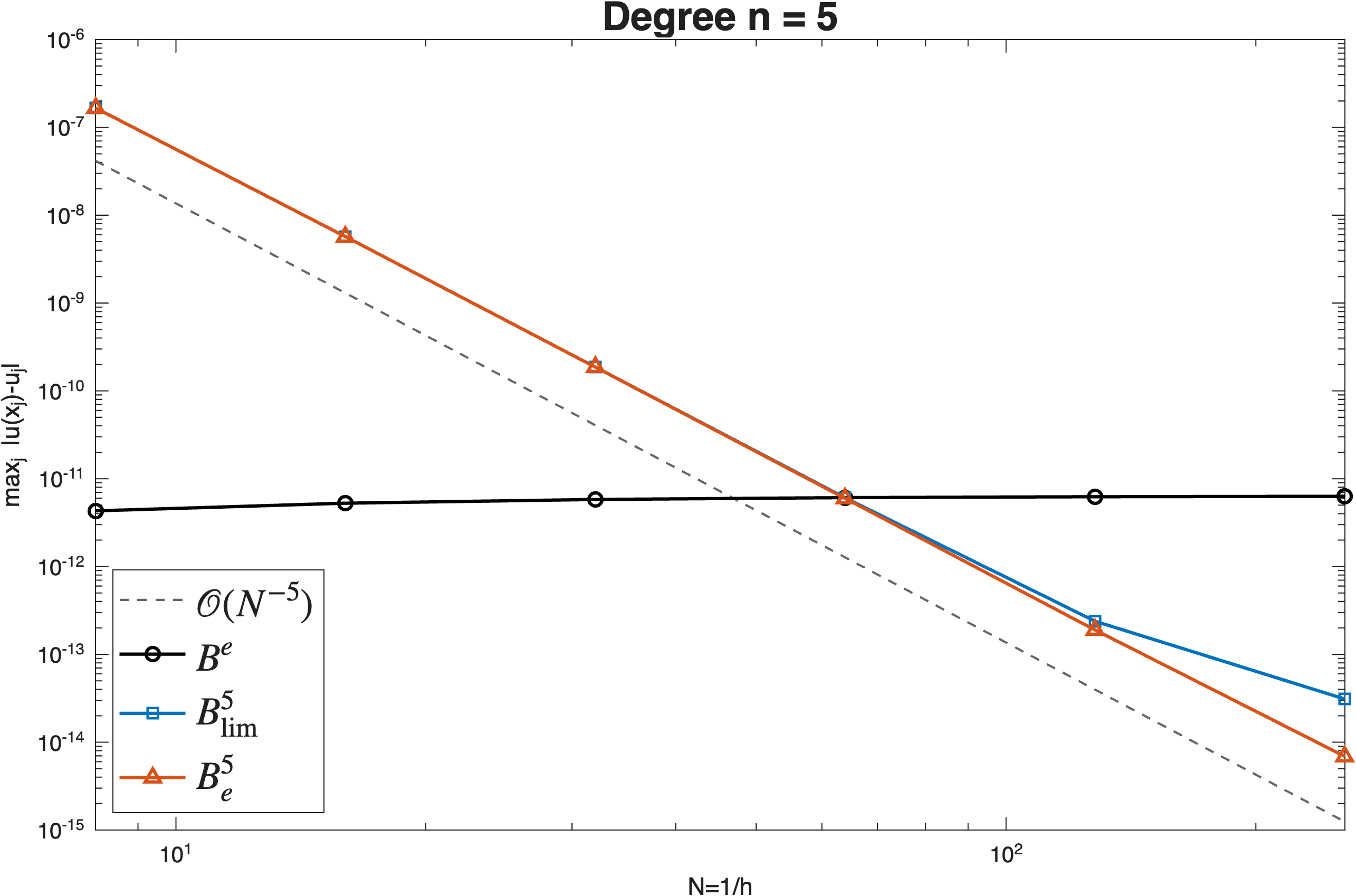}
    \end{minipage}
    \caption{Nodal errors corresponding to the bubble functions $B^e$, $B^e_n$, $B^n_{lim}$  when $\varepsilon = 10^{-12}$.}
    \label{fig:ep1e-12}
\end{figure}

For checking the order of convergence, we solved  the model problem \ref{eq:1d-model} with $f(x) = e^x$.  The exact solution of the PDE is 
\[
u(x) = \frac{e^x-1}{1-\varepsilon} +\frac{1-e}{(1-\varepsilon)(e^{1/\varepsilon}-1)}(e^{x/\varepsilon}-1).
\]
We considered the mesh size $h=1/N$, for $N=2^m$ with $m=3,4, 5, 6, 7, 8$. For estimating the dual vectors, we used the Gaussian quadrature with 10 points. Log-log plots of the maximum nodal error of the BUPG method for bubble functions $B^e$, $B^n_e$ and $B^n_{lim}$, for $n=2, 3, 3, 5$,  against the step size $h=1/N$ for $\varepsilon = 10^{-10}$   and  for $\varepsilon = 10^{-12}$, are shown in Figure \ref{fig:ep1e-10} and Figure \ref{fig:ep1e-12}, respectively.  Although, by Theorem \ref{uFE}, the method implemented by the exponential bubble function $B^e$ should recover the exact solution at the mesh nodes, the observed error floor in the exponential implementation is due to  the error in computing the dual vector, as mentioned in the introduction to Section \ref{ssec:B2}. The fact that special functions $B^n_e$ and $B^n_{lim}$ in the bubble upwinding Petrov-Galerkin method can perform better for certain range of the mesh size $h$  and higher values for $n$,  is a strong motivation for introducing the higher order polynomial BUPG. 

For degrees $n=2,3$ and $4$,  the numerical  experiments confirm that the numerical order of convergence  agrees with the predicted order  $\mathcal{O}(h^n)$  of Theorem \ref{th:T2}. For $n= 5$,  the method based on $B^n_e$ approximately retains the order of convergence $O(h^5)$. At the same time, for  $B^5_{lim}$,  we observe a decrease in approximation rate as the mesh reaches  the finest level $h=1/2^8$ and  $\varepsilon = 10^{-10}$. This can be justified by the  fact that the condition $\varepsilon \leq h^5$ of  Theorem \ref{th:T2} fails to be satisfied. We  note an improvement  of the convergence  rate  for $B^5_{lim}$ in the case  $\varepsilon = 10^{-12}$,  as the ratio  $\frac{\varepsilon}{h^5}$ is getting closer to one, see Figure \ref{fig:ep1e-12}.


\section{Conclusion} \label{sec:Conc} 
We introduced two families of bubble upwinding Petrov-Galerkin discretizations for a model convection diffusion problem that are based on special polynomials of degree $n$, for any $n \geq 2$.  For a fixed diffusion coefficient $\varepsilon$ and discretization parameter $h$ such that  $\varepsilon \leq h^n$,  we  proved  optimal  $\mathcal{O}(h^n)$  convergence estimates in the discrete infinity norm. Discretizations of multi-dimensional convection dominated problems could benefit  from using  the ideas presented in this paper  by creating  tensor-type discrete  test spaces using special bubble UPG discretization along each  stream line combined with piecewise polynomial  discretizations for  the orthogonal direction(s).

 \bibliographystyle{plain} 

 \def\cprime{$'$} \def\ocirc#1{\ifmmode\setbox0=\hbox{$#1$}\dimen0=\ht0
  \advance\dimen0 by1pt\rlap{\hbox to\wd0{\hss\raise\dimen0
  \hbox{\hskip.2em$\scriptscriptstyle\circ$}\hss}}#1\else {\accent"17 #1}\fi}
  \def\cprime{$'$} \def\ocirc#1{\ifmmode\setbox0=\hbox{$#1$}\dimen0=\ht0
  \advance\dimen0 by1pt\rlap{\hbox to\wd0{\hss\raise\dimen0
  \hbox{\hskip.2em$\scriptscriptstyle\circ$}\hss}}#1\else {\accent"17 #1}\fi}

 \end{document}